\documentclass[paper=a4, fontsize=11pt]{scrartcl}

\usepackage[T1]{fontenc}
\usepackage[utf8]{inputenc}
\usepackage[english]{babel}

\usepackage{amsmath,amssymb,amsfonts,amsthm}
\usepackage{bm}
\usepackage{dsfont}
\usepackage[pdftex]{graphicx}
\usepackage{enumitem}
\usepackage{url}
\usepackage{float}
\usepackage{array}
\usepackage{booktabs}
\floatstyle{ruled}
\newfloat{algorithm}{tbp}{loa}
\floatname{algorithm}{Algorithm}
\floatstyle{plain}
\usepackage{caption}
\usepackage[section]{placeins}

\usepackage{fullpage}
\usepackage{tikz}
\usepackage[round]{natbib}
\usepackage[colorlinks=true,citecolor=blue,urlcolor=blue]{hyperref}

\newcommand{\ind}{\mathds{1}}
\newcommand{\EE}{\mathbb{E}}
\newcommand{\PP}{\mathbb{P}}
\newcommand{\RR}{\mathbb{R}}
\newcommand{\Var}{\operatorname{Var}}
\newcommand{\diam}{\operatorname{diam}}
\newcommand{\cA}{\mathcal{A}}
\newcommand{\cD}{\mathcal{D}}
\newcommand{\cE}{\mathcal{E}}
\newcommand{\cF}{\mathcal{F}}
\newcommand{\cS}{\mathcal{S}}
\newcommand{\cV}{\mathcal{V}}
\newcommand{\cX}{\mathcal{X}}
\newcommand{\cY}{\mathcal{Y}}
\newcommand{\cell}{\cV^{(k*)}_m(x)}          % cell of the k-th tree containing x
\newcommand{\Lamz}{\Lambda_{n,\delta}}
\newcommand{\gbag}{\hat g^{\mathrm{bag}}}     % bagged trees, as in Breiman's forest
\newcommand{\gdb}{\hat g^{\mathrm{db}}}       % double bootstrap random forest
\newcommand{\gmean}{\hat g^{\mathrm{mean}}}   % mean forest
\newcommand{\grw}{\hat g^{\mathrm{rw}}}       % re-weighted forest

\newcommand{\horrule}[1]{\rule{\linewidth}{#1}}

\newcommand{\assump}[3]{%
  \begin{enumerate}[label=(#1), wide=0.5em, leftmargin=*, topsep=6pt]
  \item\label{#2} #3
  \end{enumerate}}

\theoremstyle{plain}
\newtheorem{theorem}{Theorem}
\newtheorem{corollary}[theorem]{Corollary}
\newtheorem{proposition}[theorem]{Proposition}
\newtheorem{lemma}[theorem]{Lemma}
\theoremstyle{definition}
\newtheorem{definition}[theorem]{Definition}
\newtheorem{example}{Example}

\title{
		\vspace{-1in} 	
		\usefont{OT1}{bch}{b}{n}
		\horrule{0.5pt} \\[0.4cm]
		\Large A new look at forests: the double bootstrap random forest
		\\
		\horrule{2pt} \\[0.1cm]
}

\date{\large \today}

\author{ \textbf{Jérémy Bettinger, François Portier} \\
\large \href{mailto:jeremy.bettinger@ensai.fr}{jeremy.bettinger@ensai.fr} ;
\href{mailto:francois.portier@ensai.fr}{francois.portier@ensai.fr} \\
\large Department of Statistics, \\
\large University of Rennes, ENSAI, CNRS, CREST-UMR 9194, F-35000 Rennes, France }

\begin{document}
\maketitle

\begin{abstract}
We study the \emph{double bootstrap random forest} (DBRF), a random forest for
nonparametric regression in which each tree uses two bootstrap samples drawn with
replacement, independent conditionally on the data: the first one, of size $m$, grows
the tree, and the second one provides the single observation whose response is the
prediction of the tree. As in Breiman's forest, each tree is individually inconsistent
and the accuracy of the forest comes from aggregation; unlike most theoretical analyses,
which rely on subsampling without replacement, sample splitting or partitions that
ignore the data, ours keeps both the bootstrap with replacement and splits that depend
on the responses. Whatever the splitting rule, the prediction of a tree is the response
of an observation drawn uniformly in its leaf, whose law is therefore known exactly;
when $m$ is small compared with the sample size $n$, this observation has rarely been
used to grow the tree, which weakens the dependence between a leaf and its responses.
For rules producing shape-regular leaves of controlled size, which include a CART-type
rule with constrained cuts, we establish non-asymptotic bounds showing that, 
for
suitable choices of $m$ and of the number of trees, the DBRF attains, pointwise and with
high probability, the minimax rate $n^{-1/(d+2)}$ over Lipschitz regression functions in dimension $d$.
The forest that averages all the responses of each leaf, of which the DBRF is a
randomized version, attains the same rate for any number of trees, and both forests are
also minimax optimal in sup norm when these conditions hold uniformly over the support.
\end{abstract}

\noindent\textbf{Keywords:} random forests; bagging; bootstrap; nonparametric
regression; non-asymptotic bounds; pointwise minimax rates; shape regularity;
concentration inequalities.

%==============================================================================
\section{Introduction}
%==============================================================================

Random forests \citep{breiman2001random} aggregate $K$ regression trees, each grown on a
bootstrap sample \citep{efron1979bootstrap} of the original data. Their empirical
success has motivated a large body of theoretical work, surveyed in
\cite{biau2016random}, but a persistent gap remains between the algorithm that is used
and the algorithms that are analyzed. In the practical procedure, trees are grown deep,
so that each terminal leaf contains very few points (five was the value originally
advocated by Breiman for regression), the splits depend on the responses, and resampling
is done \emph{with} replacement, possibly with fewer than $n$ draws. The difficulty
behind deep trees is structural. If a leaf contains $O(1)$ points, the tree predictor is
an average of a bounded number of responses; its variance does not vanish and the
individual tree is not consistent. The difficulty is compounded by the fact that, in
Breiman's forest, the very same bootstrap sample determines the cell \emph{and} the
responses that are averaged inside it, so that cell and responses are strongly
dependent.

Existing analyses relax one or several of these features. One line of research analyzes
\emph{purely random} partitions, which are drawn independently of the data: consistency
and rates for centered and uniform trees
\citep{biau2012analysis,genuer2012variance,arlot2014analysis}, sharp rates for centered
forests \citep{klusowski2021sharp}, and minimax optimal rates for Mondrian trees and
forests \citep{minimaxmondrian}; the pointwise rates of purely random partition
estimators, whether the partition is built by a tree or by a prototype rule, are governed
by the shape regularity of the cells \citep{bettinger2026pointwise}.

A second line analyzes partitions built from the data: consistency of Breiman's forest
under an additive model \citep{scornet2015consistency}, and the effect of subsampling and
tree depth on median and quantile forests, whose splits depend on the covariates only
\citep{duroux2018impact}. There, subsampling without replacement and early stopping play
similar roles: for uniformly distributed covariates and Lipschitz regression functions,
a forest of fully grown median trees, whose leaves contain between four and eight points
so that each tree is inconsistent, attains the same pointwise rate as a forest of
shallower trees grown on the whole sample, for a subsample size of order $n^c$ with
$c<1$; this rate is minimax in dimension one. \citet{scornet2016asymptotics} had shown
earlier that quantile forests whose leaves contain a single point are consistent when
the subsample size $a_n$ satisfies $a_n\to\infty$ and $a_n/n\to0$; both analyses rely on
subsampling without replacement. Honest forests grown on subsamples of size $s$, a power
of $n$ with exponent smaller than one but large enough, and whose leaves may contain a
bounded number of points, are shown by \citet{wager2018estimation} to be pointwise
consistent and asymptotically normal, centered at the regression function, under Lipschitz
conditions. Closer to the algorithm in use, \citet{chi2022asymptotic} derive consistency
rates for forests built with the CART criterion, on the whole sample or on subsamples
drawn without replacement, for trees of limited height and under a sufficient impurity
decrease condition, in a high-dimensional setting; \citet{klusowski2024large} prove the
consistency of CART trees for additive models when the number of covariates grows
sub-exponentially with the sample size, a property inherited by forests of such trees
grown on subsamples drawn without replacement; and \citet{arnould2023interpolation} study
forests whose trees interpolate the data, with a single point per leaf, and prove the
consistency of interpolating median forests.

Pointwise guarantees are what matters when forests are used
for inference at given values of the covariates, as for heterogeneous treatment effects,
and in this regime trees grown by adaptive recursive partitioning may behave poorly:
\citet{cattaneo2022pointwise} show that they may fail to attain any polynomial rate of
convergence in uniform norm with non-vanishing probability, even after pruning, that
some of them, such as honest regression trees, may not converge at all, and that random
forests, through subsampling and the random selection of coordinates, restore nearly
optimal rates in the model they consider. Uniform controls over cells built from the
data go back to
\citet{lugosi1996consistency} and \citet{nobel1996histogram}, and
\citet{wager2015adaptive} establish the concentration of leaf means uniformly over the
rectangles that contain enough points. For local averaging estimators in general,
\citet{bettinger2026revisiting} show that the shape regularity of the localizing sets,
that is, their almost isotropic geometry, suffices to attain the optimal pointwise and
uniform rates over Lipschitz regression functions, up to logarithmic factors, and that
the random-split condition does not guarantee shape regularity; we come back to this
notion in Section~\ref{sec:assumptions}. Finally,
the bagged nearest neighbor rule, whose base predictor is the response of the nearest
neighbor of $x$ in a resample of size $k_n$ drawn with or without replacement, is
universally consistent in regression as soon as $k_n\to\infty$ and $k_n/n\to0$
\citep{biau2010layered}, the case of classification being treated in
\citet{biau2008consistency}; in regression, it attains the minimax rate of the
integrated quadratic risk over Lipschitz functions when $d\ge3$, for
$k_n\asymp n^{d/(d+2)}$, with or without replacement \citep{biau2010rate}.

These results cover some of the features of the practical procedure separately, deep
trees and small subsamples for median and quantile forests, leaves of bounded size for
honest subsampled forests, response-dependent splits for forests built with the CART
criterion, single-observation base predictors for the bagged nearest neighbor rule; to
the best of our knowledge, none of them covers trees whose splits depend on the
responses, grown on bootstrap samples drawn with replacement, without splitting the data.

We propose to separate the two roles played by the bootstrap sample. Each tree is grown
on a first bootstrap sample, of size $m$ small compared with $n$, and predicts with the
response of a single observation, drawn in its leaf by a second bootstrap sample which
is independent of the first one conditionally on the data. The resulting estimator, the
double bootstrap random forest, is defined in Section~\ref{sec:framework} and illustrated
in Figures~\ref{fig:scheme} and~\ref{fig:dbrf}. Since $m$ is small compared with $n$, a leaf
contains many more observations than the tree has used, so that the response that is
drawn has rarely served to grow the tree; this, rather than the second bootstrap in
itself, is what weakens the dependence between a cell and its responses, and it applies
equally to the forest that averages all the responses of each leaf, which we analyze
alongside. Our contributions are the following.
\begin{enumerate}[label=(\roman*),leftmargin=*,topsep=4pt,itemsep=2pt]
\item The prediction attached to a given tree is, conditionally on the data, on the
      construction bootstrap samples and on the randomization of the splits,
      \emph{exactly} distributed according to the
      empirical conditional distribution of the responses inside the cell
      (Proposition~\ref{prop:properties}), whatever the splitting rule. In other words,
      the second bootstrap amounts to drawing, given the data and the trees, one
      observation uniformly in each leaf, independently from one tree to another, and
      all our results hold for any way of performing these draws. This makes the
      part of the error due to the second bootstrap an average of conditionally
      independent variables with explicit laws. The resulting forest is the
      conditional mean computed by the R package \texttt{quantregForest}
      \citep{meinshausen2017quantregforest}.
\item The local noise of a leaf splits into an in-bag part, of relative size of order
      $m/n$, and an out-of-bag part, whose responses are independent of the leaf
      conditionally on the covariates and which is therefore controlled as for a fixed
      cell (Proposition~\ref{prop:W}). The uniform control over the cells that
      data-dependent cells would otherwise require costs the logarithm of the number of
      rectangles and only yields the rate $(\log n/n)^{1/(d+2)}$.
\item Bounding the three terms of the error (Propositions~\ref{prop:V}, \ref{prop:W},
      \ref{prop:B}) yields a non-asymptotic, pointwise, high-probability bound
      (Theorem~\ref{thm:main}), which also covers the forest that averages all the
      responses of each leaf. Balancing gives, at a fixed confidence level and for
      explicit choices of $m$ and $K$, the rate $n^{-1/(d+2)}$
      (Corollary~\ref{cor:rate}), which is the minimax rate over Lipschitz regression
      functions \citep{stone1980optimal}. For tree-based rules
      with data-dependent splits and resampling with replacement, this single-response
      regime is not covered by the results quoted above.
\item When the three conditions on the leaves hold at every point, the same tools bound
      the error uniformly in $x$ (Theorem~\ref{thm:supnorm}): both forests then attain
      the rate $(\log n/n)^{1/(d+2)}$ (Corollary~\ref{cor:supnorm}), which is the minimax
      rate in sup norm over Lipschitz regression functions \citep{stone1982optimal}.
\end{enumerate}

Two comparisons help to situate the procedure. First, separating the sample that
determines the
cell from the sample that provides the response is reminiscent of the \emph{honesty} of
\citet{wager2018estimation}, there obtained tree by tree: each of their double-sample
trees draws a subsample of size $s$ without replacement and divides it into two halves,
one to place the splits and the other to provide the responses averaged in the leaves.
No observation is thus discarded at the level of the forest, but each tree predicts from
the $\lfloor s/2\rfloor$ observations of one half only, none of whose responses was used
to place its splits. The double bootstrap achieves a bootstrap-based sample separation
instead: the two samples are independent conditionally on the data, but both are drawn
from the whole of $P_n$, so that the response drawn in a leaf may be that of any of the
observations lying in it, including the in-bag ones, whose responses were used to grow
the tree. Second, the DBRF is a randomized version of
the forest that averages the responses of \emph{all} the observations falling in each
cell: writing $\gdb$ for the former and $\gmean$ for the latter (see
\eqref{eq:dbrf} and \eqref{eq:g2}), one has
$\gmean(x)=\EE[\gdb(x)\mid\cF]$, so that $\gmean$ has a smaller conditional
quadratic risk than $\gdb$ (see \eqref{eq:RB}). What the second bootstrap buys is
therefore not a better rate, but a base predictor whose law is known exactly: the $K$
responses are independent draws, one from the conditional distribution carried by each
tree, and their empirical distribution is an unbiased Monte Carlo approximation of the
average of these distributions, which is the estimator of quantile regression forests
\citep{meinshausen06}. This approximation is also used in practice: since version~1.3,
the R package \texttt{quantregForest} \citep{meinshausen2017quantregforest} stores,
instead of the weights of quantile regression forests, a single response per leaf and
tree, drawn uniformly among the observations of the leaf, so that the conditional mean it
returns is $\gdb$, whereas these weights give $\gmean$; we come back to this point in
Section~\ref{sec:discussion}.

The setting and the notation are fixed below.
Section~\ref{sec:framework} introduces the estimator, Section~\ref{sec:assumptions} the
assumptions and Section~\ref{sec:results} the main results.
Section~\ref{sec:discussion} discusses the scope of the results and states some open
problems. The auxiliary results on which the proofs rely are gathered in
Appendix~\ref{app:aux}, and the main results are proved in Appendix~\ref{app:proofs}.

\subsection*{Setting and notation}

Let $g:\RR^d\to\RR$ be a Borel function and let $(X,Y)$ and
$(X_1,Y_1),\dots,(X_n,Y_n)$ be independent and identically distributed random elements
of $\RR^d\times\RR$, with common distribution $P$, obeying the regression model
\begin{equation}\label{eq:model}
Y = g(X)+\varepsilon,\qquad \EE[\varepsilon\mid X]=0 ,
\end{equation}
and set $\varepsilon_i = Y_i-g(X_i)$ for $i=1,\dots,n$. Our aim is to estimate $g$ at a
point $x$ which is fixed throughout: every object introduced below depends on it, and
uniformity in $x$ is only considered in Theorem~\ref{thm:supnorm} and
Corollary~\ref{cor:supnorm}. From Section~\ref{sec:assumptions} on, $x$ is assumed
to lie in the compact set $S_X$ carrying the distribution of $X$.

Stating the model as in \eqref{eq:model} names the estimand pointwise, as a pointwise
result requires; by itself, however, \eqref{eq:model} determines $g$ only up to a
$P_X$-null set, like the conditional expectation of $Y$ given $X$. The ambiguity is
removed by \ref{cond:L}. Indeed, under \ref{cond:X} the support of $P_X$ is $S_X$, and
two functions continuous on $S_X$ that agree $P_X$-almost everywhere agree on $S_X$,
since the relatively open subset of $S_X$ on which they differ would otherwise have
positive mass; hence the Lipschitz function $g$ of \eqref{eq:model} is the only
continuous version of $\EE[Y\mid X=\cdot\,]$ on $S_X$, and $g(x)$ is unambiguously
defined for every $x\in S_X$.

We identify a finite measure with the linear functional it defines, writing
$Q(f)=\int f\,dQ$; thus $P(f)=\EE[f(X,Y)]$ and the empirical measure is
$P_n(f)=n^{-1}\sum_{i=1}^n f(X_i,Y_i)$. When the argument is a Borel set
$A\subset\RR^d$ instead of a function, the notation refers to the first marginal:
$P(A)=\PP(X\in A)$ and $P_n(A)=P_n(\ind_A(X))=n^{-1}\#\{i\le n\,:\,X_i\in A\}$.
Throughout, $\cA$ denotes a deterministic class of Borel subsets of $\RR^d$, and its
shattering coefficient is
\[
\cS_{\cA}(n)
= \max_{z_1,\dots,z_n\in\RR^d}\#\big\{A\cap\{z_1,\dots,z_n\}\, :\, A\in\cA\big\} .
\]
If $\cA$ has finite Vapnik--Chervonenkis dimension $v$, then $\cS_{\cA}(n)\le (n+1)^v$
for all $n\ge1$. The class of axis-aligned rectangles of $\RR^d$, that is, of products of
$d$ intervals, open, closed or half-open and possibly unbounded, to which all the cells
considered below belong, has $v=2d$. Throughout, $\|\cdot\|$ is the Euclidean norm on
$\RR^d$, and the diameter of a bounded set $A\subset\RR^d$ is taken with respect to it:
$\diam(A)=\sup_{y,z\in A}\|y-z\|$. The Lebesgue measure is denoted by $\lambda$ and, for a
bounded rectangle $R$, $h_-(R)$ and $h_+(R)$ denote its smallest and largest edge
lengths, so that $\lambda(R)\ge h_-(R)^d$ and $\diam(R)\le\sqrt d\,h_+(R)$.

%==============================================================================
\section{The double bootstrap random forest}\label{sec:framework}
%==============================================================================

Three integers govern the procedure: the sample size $n$; the number $m\le n$ of
bootstrap draws used to grow each tree; and the number $K\ge1$ of trees that are
aggregated. The last two are tuning parameters, chosen in Corollary~\ref{cor:rate} as
$m\asymp n^{d/(d+2)}\log n$ and $K\asymp n^{2/(d+2)}$ at a fixed confidence level.

Conditionally on the sample $\cD_n = (X_i,Y_i)_{i=1,\dots,n}$, let
$(X^{*}_{1},Y^{*}_{1}),\dots,(X^{*}_{m},Y^{*}_{m})$ be independent and identically
distributed with common distribution $P_n$, that is, drawn with replacement from
$\cD_n$, and let $P^*_m(f)=m^{-1}\sum_{i=1}^m f(X^*_i,Y^*_i)$ be the associated
$m$-bootstrap empirical measure. Note that a bootstrap sample may contain several copies
of the same observation. For each $k\in\{1,\dots,K\}$ we draw two bootstrap samples,
independent conditionally on $\cD_n$: a \emph{construction} sample
$(X^{(k*)}_i,Y^{(k*)}_i)_{i=1,\dots,m}$, with
empirical measure $P^{(k*)}_m$, used to grow the $k$-th tree by CART or by any other
rule, which induces a partition $\cV^{(k*)}_m$ whose cell containing $x$, also called the
leaf of $x$, is denoted by
$\cell$; and a \emph{prediction} sample $(X^{(k**)}_i,Y^{(k**)}_i)_{i\ge1}$, an infinite
sequence of independent draws from $P_n$. Conditionally on $\cD_n$, these $2K$ samples
are mutually independent.
We realize the construction samples through their indices:
$(X^{(k*)}_j,Y^{(k*)}_j)=(X_{I^{(k)}_j},Y_{I^{(k)}_j})$, where the $I^{(k)}_j$,
$j\le m$, $k\le K$, are independent, uniformly distributed on $\{1,\dots,n\}$, and
independent of $\cD_n$ and of the prediction samples. An observation is \emph{in-bag} for the $k$-th tree if its index
belongs to $B_k:=\{I^{(k)}_1,\dots,I^{(k)}_m\}$, and \emph{out-of-bag} otherwise. The
splitting rule may use an additional randomization, such as the random choice of a
subset of coordinates at each node, as well as the covariates of all the observations,
for instance to choose the root cell or to control the number of observations falling in
each node: we assume that the $k$-th partition is a measurable function of
$(X_1,\dots,X_n)$, of the $k$-th construction sample and of a random element $\xi_k$, the
$\xi_k$ being independent of one another, of $\cD_n$, of the indices $I^{(k)}_j$ and of
the prediction samples.
The responses of the out-of-bag observations are therefore never used to grow the $k$-th
tree and, by a slight abuse of language, we say that an observation has been used to
grow the tree when it is in-bag. The double-sample trees of \citet{wager2018estimation}
rely on the same separation: their splits may use the covariates of the observations
that provide the responses averaged in the leaves, but not these responses. We write
\[
\cF = \sigma\Big(\cD_n,\ \big(I^{(k)}_j\big)_{j\le m,\,k\le K},\
\xi_1,\dots,\xi_K\Big),
\]
which contains the construction samples, so that, conditionally on $\cF$, all the cells
$\cell$ and all the in-bag sets $B_k$, $k=1,\dots,K$, are fixed.

A second sample of fixed size could miss the $k$-th cell altogether, in which case the
effort of growing the tree would be wasted. We therefore let the prediction sample run
until it hits the cell: we define the first-hit index
\begin{equation}\label{eq:Nk}
N_k(x) = \min\big\{i\ge1\, :\, X^{(k**)}_i\in\cell\big\},
\end{equation}
which is almost surely finite as soon as $P_n(\cell)>0$, and we set
\[
\cX^{**}_k(x) = X^{(k**)}_{N_k(x)},\qquad
\cY^{**}_k(x) = Y^{(k**)}_{N_k(x)},\qquad
\cE^{**}_k(x) = \cY^{**}_k(x)-g\big(\cX^{**}_k(x)\big).
\]

\begin{definition}[Double bootstrap random forest]\label{def:dbrf}
The double bootstrap random forest estimator is
\begin{equation}\label{eq:dbrf}
\gdb(x) = K^{-1}\sum_{k=1}^{K}\cY^{**}_k(x).
\end{equation}
\end{definition}

\begin{figure}[tbp]
\centering
\begin{tikzpicture}[x=1cm,y=1cm,
  box/.style={draw,rounded corners=2pt,align=center,inner sep=4pt,font=\small},
  arr/.style={->,>=stealth,semithick},
  lab/.style={font=\scriptsize,align=center}]
\node[box] (D) at (0,0) {data\\ $\cD_n$};
\node[box] (C) at (4.4,1.1) {construction sample\\ $m$ draws from $\cD_n$};
\node[box] (T) at (9.7,1.1) {tree grown on it\\ cell $\cell\ni x$};
\node[box] (P) at (4.4,-1.1) {prediction sample\\ draws from $\cD_n$};
\node[box] (H) at (9.7,-1.1) {first draw in the cell\\ response $\cY^{**}_k(x)$};
\draw[dashed,rounded corners=3pt] (2.35,-1.95) rectangle (11.75,1.95);
\node[lab,anchor=south] at (7.05,1.98) {tree $k$, for $k=1,\dots,K$, independently
conditionally on $\cD_n$};
\node[box] (G) at (7.05,-3.45) {forest:\quad
$\gdb(x)=\dfrac1K\displaystyle\sum_{k=1}^K\cY^{**}_k(x)$};
\draw[arr] (D.north east) -- node[lab,above,sloped]{bootstrap 1} (C.west);
\draw[arr] (D.south east) -- node[lab,below,sloped]{bootstrap 2} (P.west);
\draw[arr] (C) -- node[lab,above]{splitting rule} (T);
\draw[arr] (P) -- node[lab,above]{stop at $N_k(x)$} (H);
\draw[arr] (T) -- node[lab,right]{cell} (H);
\draw[arr] (7.05,-1.95) -- node[lab,right]{average over $k$} (G.north);
\end{tikzpicture}
\caption{Structure of the double bootstrap random forest at a point $x$. Each tree uses
two bootstrap samples drawn from the same data, independent conditionally on $\cD_n$:
the first one grows the tree and determines the cell $\cell$ containing $x$; the second
one is drawn until it hits this cell, and the response of its first point in the cell is
the prediction of the tree. The forest averages these $K$ responses.}
\label{fig:scheme}
\end{figure}
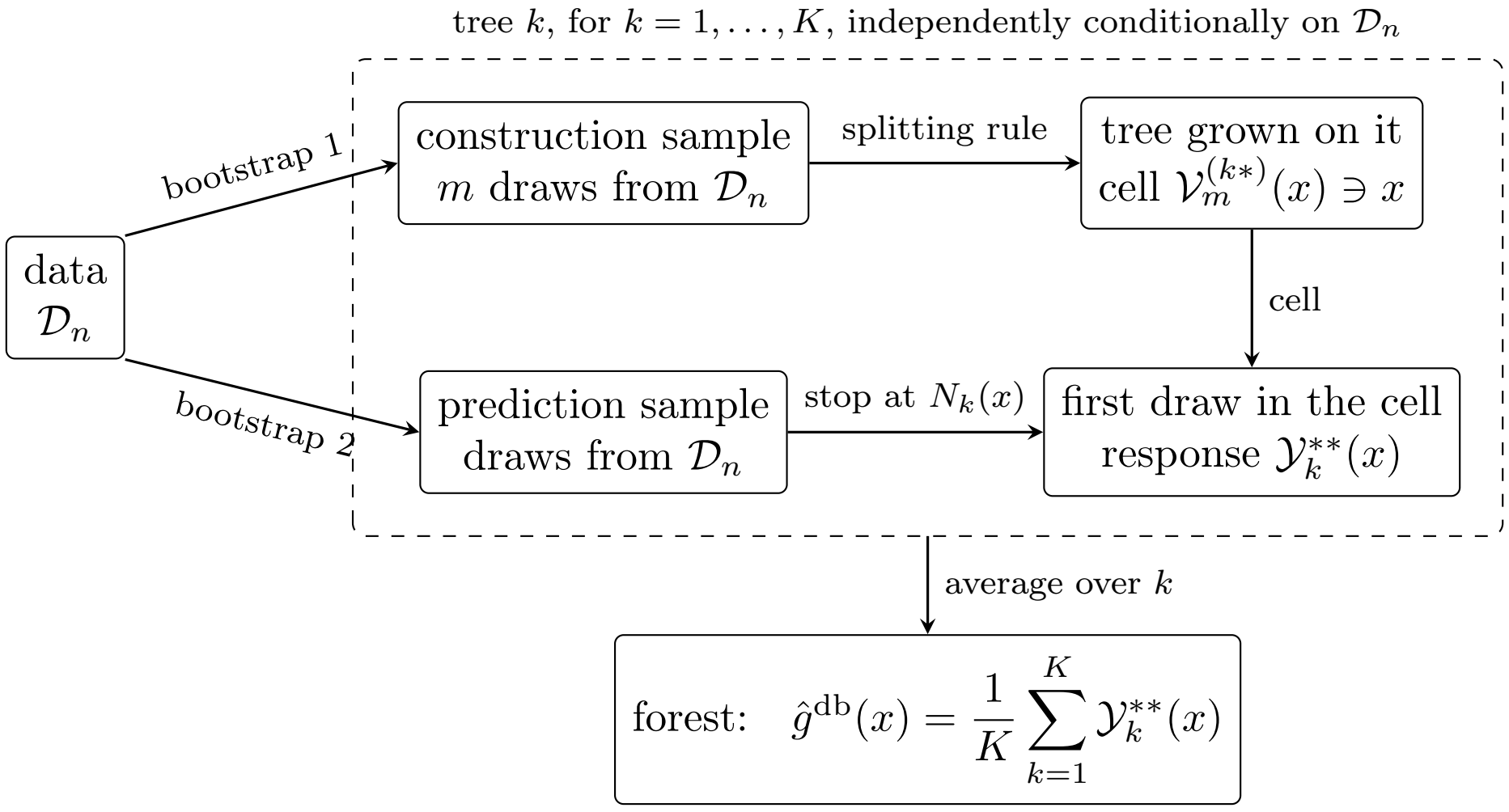

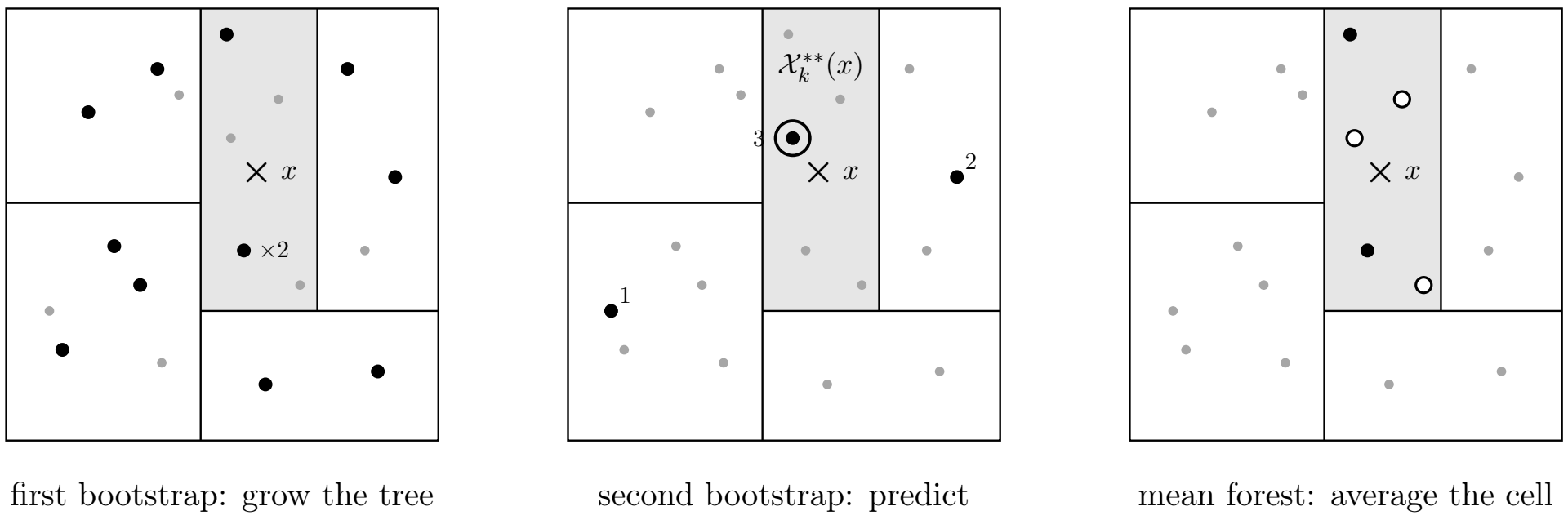
\begin{figure}[tbp]
\centering
\begin{tikzpicture}[scale=3.5,line width=0.45pt]
% the data, common to both panels
\def\data{(0.13,0.21),(0.31,0.36),(0.19,0.76),(0.35,0.86),(0.55,0.44),
          (0.63,0.79),(0.51,0.94),(0.86,0.16),(0.90,0.61),(0.79,0.86),
          (0.60,0.13),(0.25,0.45),(0.52,0.70),(0.40,0.80),(0.83,0.44),
          (0.10,0.30),(0.68,0.36),(0.36,0.18)}
% ---------------- left panel: first bootstrap, the tree ----------------
\begin{scope}
  \fill[black!10] (0.45,0.3) rectangle (0.72,1);
  \draw (0,0) rectangle (1,1);
  \draw (0.45,0)--(0.45,1);
  \draw (0,0.55)--(0.45,0.55);
  \draw (0.45,0.3)--(1,0.3);
  \draw (0.72,0.3)--(0.72,1);
  \foreach \p in \data {\fill[black!35] \p circle (0.011);}
  \foreach \p in {(0.13,0.21),(0.31,0.36),(0.19,0.76),(0.35,0.86),(0.55,0.44),
                  (0.51,0.94),(0.86,0.16),(0.90,0.61),(0.79,0.86),(0.60,0.13),
                  (0.25,0.45)}
     {\fill \p circle (0.016);}
  \node[scale=0.5,anchor=west] at (0.565,0.44) {$\times2$};
  \draw (0.58,0.62) node[scale=0.75] {$\boldsymbol\times$};
  \node[scale=0.6] at (0.655,0.62) {$x$};
  \node[scale=0.7] at (0.5,-0.13) {first bootstrap: grow the tree};
\end{scope}
% ---------------- right panel: second bootstrap, the prediction ----------------
\begin{scope}[xshift=1.3cm]
  \fill[black!10] (0.45,0.3) rectangle (0.72,1);
  \draw (0,0) rectangle (1,1);
  \draw (0.45,0)--(0.45,1);
  \draw (0,0.55)--(0.45,0.55);
  \draw (0.45,0.3)--(1,0.3);
  \draw (0.72,0.3)--(0.72,1);
  \foreach \p in \data {\fill[black!35] \p circle (0.011);}
  \foreach \p/\lab in {(0.10,0.30)/1,(0.90,0.61)/2}
     {\fill \p circle (0.016); \node[scale=0.5,anchor=south west] at \p {\lab};}
  \fill (0.52,0.70) circle (0.016);
  \node[scale=0.5,anchor=east] at (0.475,0.70) {3};
  \draw (0.58,0.62) node[scale=0.75] {$\boldsymbol\times$};
  \node[scale=0.6] at (0.655,0.62) {$x$};
  \draw[line width=0.7pt] (0.52,0.70) circle (0.04);
  \node[scale=0.6] at (0.585,0.865) {$\cX^{**}_k(x)$};
  \node[scale=0.7] at (0.5,-0.13) {second bootstrap: predict};
\end{scope}
% ---------------- right panel: the mean forest ----------------
\begin{scope}[xshift=2.6cm]
  \fill[black!10] (0.45,0.3) rectangle (0.72,1);
  \draw (0,0) rectangle (1,1);
  \draw (0.45,0)--(0.45,1);
  \draw (0,0.55)--(0.45,0.55);
  \draw (0.45,0.3)--(1,0.3);
  \draw (0.72,0.3)--(0.72,1);
  \foreach \p in \data {\fill[black!35] \p circle (0.011);}
  % in-bag observations of the cell
  \foreach \p in {(0.55,0.44),(0.51,0.94)} {\fill \p circle (0.016);}
  % out-of-bag observations of the cell
  \foreach \p in {(0.63,0.79),(0.52,0.70),(0.68,0.36)}
     {\filldraw[fill=white,line width=0.6pt] \p circle (0.018);}
  \draw (0.58,0.62) node[scale=0.75] {$\boldsymbol\times$};
  \node[scale=0.6] at (0.655,0.62) {$x$};
  \node[scale=0.7] at (0.5,-0.13) {mean forest: average the cell};
\end{scope}
\end{tikzpicture}
\caption{One tree of the double bootstrap random forest and of the mean forest. The
three panels show the same data (gray points). Left: the $k$-th construction bootstrap sample (black points), drawn with
replacement from the data, the point marked $\times2$ being drawn twice, produces a partition;
the cell $\cell$ containing the query point $x$ is shaded. Middle: the same partition,
together with the first draws of the $k$-th prediction bootstrap sample, independent of
the construction sample given the data and numbered in their order; this sample is drawn
until it hits the cell, and the first point to do so, $\cX^{**}_k(x)$, supplies the
response $\cY^{**}_k(x)$. Here, as is typical (Section~\ref{sec:results}), this
observation is out-of-bag: its response was not used to grow the tree. The double bootstrap random forest
$\gdb$ averages these $K$ single responses. Right: the mean forest $\gmean$
replaces this single draw by the mean of the responses of all the observations lying in
the cell, each counted once: the two in-bag ones (black), whose responses were used to grow
the tree, and the three out-of-bag ones (open circles).}
\label{fig:dbrf}
\end{figure}

Algorithm~\ref{alg:dbrf} describes the procedure step by step, Figure~\ref{fig:scheme}
displays its structure, and Figure~\ref{fig:dbrf} illustrates one tree.

\begin{algorithm}[tbp]
\caption{Double bootstrap random forest at a point $x$}\label{alg:dbrf}
\begin{enumerate}[label=\textbf{\arabic*.},leftmargin=*,itemsep=2pt,topsep=4pt]
\item[] \textbf{Input:} the data $\cD_n=(X_i,Y_i)_{i\le n}$, a query point $x$, the number
      $m\le n$ of construction draws, the number $K$ of trees and a splitting rule.
\item[] \textbf{For} $k=1,\dots,K$, independently conditionally on $\cD_n$:
\item \emph{Construction bootstrap.} Draw $I^{(k)}_1,\dots,I^{(k)}_m$ independently and
      uniformly in $\{1,\dots,n\}$, and set
      $(X^{(k*)}_j,Y^{(k*)}_j)=(X_{I^{(k)}_j},Y_{I^{(k)}_j})$ for $j\le m$. The
      observations whose index belongs to $B_k=\{I^{(k)}_1,\dots,I^{(k)}_m\}$ are in-bag,
      the others are out-of-bag.
\item \emph{Tree.} Grow a tree on the construction sample with the splitting rule, using
      the randomization $\xi_k$ and the covariates $X_1,\dots,X_n$ if needed, and let
      $\cell$ be the cell of the resulting partition that contains $x$.
\item \emph{Prediction bootstrap.} Conditionally on $\cD_n$, draw a sequence
      $(X^{(k**)}_i,Y^{(k**)}_i)_{i\ge1}$ of independent uniform draws from $\cD_n$,
      independent of $I^{(k)}_1,\dots,I^{(k)}_m$ and of $\xi_k$, and stop at the first
      index $N_k(x)$ such that $X^{(k**)}_{N_k(x)}\in\cell$.
\item \emph{Base prediction.} Set $\cY^{**}_k(x)=Y^{(k**)}_{N_k(x)}$.
\item[] \textbf{Output:} $\gdb(x)=K^{-1}\sum_{k=1}^K\cY^{**}_k(x)$.
\end{enumerate}
\smallskip
\noindent Steps~3 and~4 amount to drawing one observation uniformly among those of
$\cD_n$ that lie in $\cell$ (Proposition~\ref{prop:properties}). Replacing them by the
mean of the responses of all these observations gives the mean forest $\gmean(x)$ of
\eqref{eq:g2}; replacing them by the mean of the responses of the construction sample
lying in $\cell$, counted with multiplicity, gives the bagged estimator $\gbag(x)$
of \eqref{eq:g0}.
\end{algorithm}

Each base predictor in \eqref{eq:dbrf} is thus a single observation, drawn inside the
cell grown by the first bootstrap sample. Averaging the responses of the first five hits
instead of the first one, by analogy with Breiman's default leaf size, changes nothing
essential to the analysis and only makes the notation heavier; we therefore stick to
\eqref{eq:Nk}. For
comparison, the classical bagged tree estimator, in which the same bootstrap sample is
used for the cell and for the prediction, reads
\begin{equation}\label{eq:g0}
\gbag(x) = K^{-1}\sum_{k=1}^{K}\hat T_k(x),
\qquad
\hat T_k(x) :=
\frac{P^{(k*)}_{m}\big(Y\ind_{\cell}(X)\big)}{P^{(k*)}_{m}\big(\ind_{\cell}(X)\big)}.
\end{equation}
The estimator $\gdb$ differs from $\gbag$ in that two bootstrap samples, drawn
independently from $P_n$, are used instead of a single one. The
base predictors of $\gbag$ average the in-bag responses of the leaf, which the splitting
rule may have selected.

\begin{table}[tbp]
\centering
\footnotesize
\setlength{\tabcolsep}{3pt}
\renewcommand{\arraystretch}{1.25}
\begin{tabular}{>{\raggedright\arraybackslash}p{1.95cm}
                >{\raggedright\arraybackslash}p{2.4cm}
                >{\raggedright\arraybackslash}p{2.8cm}
                >{\raggedright\arraybackslash}p{2.55cm}
                >{\raggedright\arraybackslash}p{2.1cm}
                >{\raggedright\arraybackslash}p{2.75cm}}
\toprule
Forest & Sample growing each tree & Splits & Value of the leaf of $x$
& Responses per tree & Main guarantee \\
\midrule
Breiman \citep{breiman2001random}
& bootstrap: $n$ draws with replacement
& CART criterion over a random subset of coordinates; deep trees
& mean of the in-bag responses of the leaf, counted with multiplicity
& \textbf{a bounded number} ($5$ by default): inconsistent tree
& consistency in additive models, for a subsampling variant
  \citep{scornet2015consistency} \\
Honest forest \citep{wager2018estimation}
& subsample of $s=o(n)$ points without replacement, split into two halves
& any rule on the first half satisfying random-split and $\alpha$-regularity
& mean of the responses of the second half lying in the leaf
& \textbf{a bounded number} (between $k$ and $2k-1$): inconsistent tree
& pointwise consistency and asymptotic normality \\
Mondrian forest \citep{minimaxmondrian}
& none: the partition is drawn independently of the data
& Mondrian process: direction chosen with probability proportional to the side length,
  uniform position, lifetime growing with $n$
& mean of all the responses of the leaf
& growing with $n$: consistent tree
& minimax rates for the integrated risk over $s$-Hölder functions, $s\le1$ for trees
  and forests, $s\in(1,2]$ for forests \\
DBRF $\gdb$ (this paper)
& bootstrap: $m\asymp n^{d/(d+2)}\log n$ draws with replacement
& any rule satisfying \ref{cond:R}, \ref{cond:large} and \ref{cond:S};
  of order $\log n$ bootstrap points per leaf
& one response drawn uniformly among the observations of the leaf, by a second
  bootstrap
& \textbf{a single one}: inconsistent tree
& pointwise minimax rate in probability, for
  $K\asymp n^{2/(d+2)}$ (Corollary~\ref{cor:rate}) \\
Mean forest $\gmean$ (this paper)
& as for $\gdb$
& as for $\gdb$
& mean of all the responses of the leaf
& of order $n^{2/(d+2)}$: consistent tree
& the same rate, for every $K$ (Corollary~\ref{cor:rate}) \\
\bottomrule
\end{tabular}
\caption{Five forests compared: how each tree is grown, how the value of the leaf
containing $x$ is computed and from how many responses, and the main theoretical
guarantee available. In Breiman's forest, in the honest forest and in the DBRF
$\gdb$, each tree predicts from a bounded number of responses (in bold), so that
the individual trees are inconsistent and the forest owes its accuracy to aggregation;
in the Mondrian forest and in the mean forest $\gmean$, this number grows with $n$
and each tree is already consistent. The guarantees of the honest forest and of the last
two rows hold for Lipschitz regression functions.}
\label{tab:comparison}
\end{table}

The double bootstrap naturally brings forward the following object: the empirical
conditional measure carried by the $k$-th tree, defined for every Borel set
$A\subset\RR$ by
\begin{equation}\label{eq:condmeas}
\hat P_k(A\mid x)
= \frac{\sum_{i=1}^n\delta_{Y_i}(A)\,\ind_{\cell}(X_i)}{\sum_{i=1}^n\ind_{\cell}(X_i)} .
\end{equation}
A forest may then be seen as a collection of probability measures rather than of real
numbers, which is the point of view of quantile regression forests
\citep{meinshausen06}: the mixture $K^{-1}\sum_k\hat P_k(\cdot\mid x)$ is exactly their
estimator of the conditional distribution of $Y$ given $X=x$, whose weights are
normalized tree by tree and computed on all the observations. Two features of
\eqref{eq:condmeas} are used below. Its mean,
\begin{equation}\label{eq:g2}
\gmean(x) = K^{-1}\sum_{k=1}^{K}\int y\,\hat P_k(dy\mid x),
\end{equation}
is the forest that averages the responses of \emph{all} the observations lying in each
cell (see Table~\ref{tab:comparison}), whereas each tree of Breiman's forest only averages the responses of the points of
its own resample \citep{biau2016random}. Its expression is the one given by
\citet{biau2016random} for a forest without resampling, except that its cells are grown
here on bootstrap samples; we call it the \emph{mean forest}. By
Proposition~\ref{prop:properties}(ii) below, it is the conditional expectation of
$\gdb(x)$ given $\cF$. Its residual counterpart $\hat P^{\varepsilon}_k(\cdot\mid x)$,
obtained by replacing $\delta_{Y_i}$ with $\delta_{\varepsilon_i}$ in
\eqref{eq:condmeas}, is the exact conditional law, given $\cF$, of the noise of a base
predictor, by
Proposition~\ref{prop:properties} below. Estimators built on the construction bootstrap
alone, which stay closer to Breiman's algorithm, are discussed in
Section~\ref{sec:discussion}; the analysis below concerns $\gdb$ and, through
Theorem~\ref{thm:main}, $\gmean$.

Table~\ref{tab:comparison} compares these two estimators with Breiman's forest, which is
$\gbag$ with $m=n$ and a random choice of candidate coordinates at each node, and
with two forests whose analysis is well established. As in Breiman's forest, the trees of
$\gdb$ are individually inconsistent and the accuracy of the forest comes from
aggregation, but for a different reason. Breiman's trees are refined until their leaves
contain a few points of a bootstrap sample of size $n$, whereas, for the choices of
Corollary~\ref{cor:rate}, a leaf of $\gdb$ contains of order $n^{2/(d+2)}$ observations,
as do the cells of a partitioning estimate of optimal size, and the tree uses a single
one of them; the mean forest $\gmean$, which uses them all, is consistent tree by tree.

%==============================================================================
\section{Assumptions}\label{sec:assumptions}
%==============================================================================

The first three conditions bear on the distribution of the data.

\assump{X}{cond:X}{\emph{Design.} The random variable $X$ admits a density $f_X$ with
respect to the Lebesgue measure, which vanishes outside a compact rectangle
$S_X\subset\RR^d$ with nonempty interior and satisfies $f_X\ge b$ almost everywhere on
$S_X$, for some $b>0$.}

\assump{E}{cond:E}{\emph{Noise.} The random variable $\varepsilon = Y - g(X)$ is
sub-Gaussian conditionally on $X$ with parameter $\sigma^2$. That is,
$\EE[\varepsilon\mid X]=0$ and, for all $s\in\RR$,
$\EE[\exp(s\varepsilon)\mid X]\le\exp(s^2\sigma^2/2)$.}

\assump{L}{cond:L}{\emph{Smoothness.} The regression function $g$ is $L$-Lipschitz on
$S_X$: $|g(y)-g(z)|\le L\|y-z\|$ for all $y,z\in S_X$.}

Under \ref{cond:X}, any rectangle $R$ satisfies $P(R)=P(R\cap S_X)\ge b\,\lambda(R\cap S_X)$,
and $X_1,\dots,X_n$ belong to $S_X$ almost surely. The trees may be grown from any root
cell, for instance $\RR^d$ or the smallest rectangle containing $X_1,\dots,X_n$, as
allowed in Section~\ref{sec:framework}: their cells are rectangles, and the conditions below only involve their intersections with $S_X$.
Assumption \ref{cond:E} implies in particular
$\EE[\varepsilon^2\mid X]\le\sigma^2$; a more restrictive, and often assumed, version of
it is that $\varepsilon$ is independent of $X$ and sub-Gaussian with parameter
$\sigma^2$. Assumption \ref{cond:L} is the usual smoothness condition, under which the
pointwise minimax rate is $n^{-1/(d+2)}$ \citep{stone1980optimal}.

The next three conditions are requirements on the tree-growing rule, not on $P$. They
involve two constants, $\gamma>8$ and $c_n>\gamma$, and the logarithmic factor
\begin{equation}\label{eq:Lambda}
\Lamz = \log\!\left(\frac{4(2n+1)^{2d}}{\delta}\right),
\end{equation}
in which $\delta\in(0,1)$ is the level at which the results below are stated: $\Lamz$ is
the price of a union bound over the rectangles of $\RR^d$. We also write
$\kappa_\gamma:=\gamma-2\sqrt{2\gamma}=\gamma(1-\sqrt{8/\gamma})$, which is positive
since $\gamma>8$. Throughout, the number of trees satisfies $K\le4(2n+1)^{2d}/\delta$,
that is, $\log K\le\Lamz$; this only excludes absurdly large forests.

\assump{R}{cond:R}{\emph{Regularity.} There is $\beta\ge1$ such that the leaves
containing $x$ satisfy, on average over the trees,
\[
\frac1K\sum_{k=1}^K\rho\big(\cell\cap S_X\big)\ \le\ \beta,
\qquad\text{where}\quad
\rho(C):=\frac{h_+(C)}{\lambda(C)^{1/d}}
\]
is the shape factor of a bounded rectangle $C$, with $\rho(C)=+\infty$ if
$\lambda(C)=0$.}

\assump{Large}{cond:large}{\emph{Largeness.} For all $k\in\{1,\dots,K\}$,
\[
m\,P^{(k*)}_m\big(\cell\big)\ \ge\ \gamma\,\Lamz
= \gamma\log\!\left(\frac{4(2n+1)^{2d}}{\delta}\right),
\]
that is, the leaf containing $x$ carries at least $\gamma\Lamz$ of the $m$ bootstrap
points that grew the tree.}

\assump{S}{cond:S}{\emph{Stopping rule.} For all $k\in\{1,\dots,K\}$,
$\ m\,P^{(k*)}_m\big(\cell\big)\ \le\ c_n\,\Lamz$.}

These conditions only involve the leaves containing $x$, which are the only ones used
below, except in Theorem~\ref{thm:supnorm}, where they are required at every point. They are measurable with respect to $\cF$, and we write $\Omega_0$ for the event
on which \ref{cond:R}, \ref{cond:large} and \ref{cond:S} hold. A splitting rule may
enforce them, in which case $\Omega_0$ is the whole space, or they may only hold with
high probability, as in Examples~\ref{ex:grid} and~\ref{ex:cart}; the results below are stated on
$\Omega_0$, in the following sense. A statement of the form ``with probability at
least $1-\eta$, on $\Omega_0$, the property $\Pi$ holds'' means that
\[
\PP\big(\Omega_0\cap\{\Pi\text{ fails}\}\big)\ \le\ \eta ,
\]
that is, there is an event $\Omega_1$ with $\PP(\Omega_1)\ge1-\eta$ such that $\Pi$ holds
on $\Omega_0\cap\Omega_1$; conditional versions given $(X_i)_{i\le n}$ are understood in
the same way. This is a joint probability, not a conditional probability given
$\Omega_0$: it holds whatever the probability of $\Omega_0$, and gives
$\PP(\Pi\text{ fails})\le\eta+\PP(\Omega_0^c)$, which is informative when $\Omega_0$ has
probability close to one, as in Examples~\ref{ex:grid} and~\ref{ex:cart}, or is the whole space, as for a
rule enforcing the conditions.

Since $\lambda(C)\ge h_-(C)^d$, one has $\rho(C)\le h_+(C)/h_-(C)$:
\ref{cond:R} holds as soon as every leaf containing $x$ has aspect ratio at most
$\beta$, but it only bounds an average over the trees, so that a few elongated leaves are
allowed.

Condition \ref{cond:R} is a shape-regularity requirement, a notion introduced in
\citet{bettinger2026revisiting}. In \citet{bettinger2026pointwise}, it is stated, cell by
cell, in the form $\diam(V)^d\le\gamma_{\mathrm{sr}}\,\lambda(V)$: for a rectangle,
$\rho(V)^d\le\diam(V)^d/\lambda(V)\le d^{d/2}\rho(V)^d$, since
$h_+(V)\le\diam(V)\le\sqrt d\,h_+(V)$, so that the two forms are equivalent up to the
factor $\sqrt d$; both are also equivalent to a bound on the aspect ratio, since
$\rho(V)\le h_+(V)/h_-(V)\le\rho(V)^d$. Shape regularity is the geometric property that
controls the bias of local averaging estimators: \citet{bettinger2026revisiting} show
that, for Lipschitz regression functions, it suffices to attain the optimal pointwise and
uniform rates, up to logarithmic factors, and that a poor shape regularity degrades the
bound: on an explicit anisotropic example, treated non-asymptotically, localizing sets
whose aspect ratio grows with $n$ lead to suboptimal rates. They also show that the random-split condition, under which every direction is
split with positive probability and which is known to ensure consistency and vanishing
cell diameters, does not guarantee these rates, whereas a simple constraint on the
admissible splits restores them. The same mechanism is at work here: the bias bound of
Proposition~\ref{prop:B}, hence the bounds of Theorems~\ref{thm:main}
and~\ref{thm:supnorm}, grow linearly with the average shape factor $\beta$ of
\ref{cond:R}, so that elongated leaves degrade them. Among purely random constructions, Mondrian trees are shape-regular in probability
\citep{bettinger2026pointwise}, whereas centered and uniform trees are not
\citep{bettinger2026pointwise,bettinger2026revisiting}.
For the latter, when $d\ge2$, the numbers of cuts made along each of the $d$ coordinates
during the $s$ splits that lead to a cell fluctuate by order $\sqrt s$ around $s/d$, so
that the aspect ratio of this cell grows exponentially in the square root of the number
of splits: it exceeds $e^{c\sqrt s}$, for some constant $c>0$, with probability bounded
away from zero. For centered trees, this holds for the cell containing any point $x$
\citep[Proposition~22]{bettinger2026revisiting}; for uniform trees, it is established for
the cell containing the corner $0$ \citep{bettinger2026revisiting} and for a cell reached
by a fixed sequence of splits \citep{bettinger2026pointwise}.
Mondrian trees escape this phenomenon because the direction of each split is chosen with
probability proportional to the current side length, which corrects the elongation of
the cell \citep{bettinger2026pointwise}. Condition \ref{cond:R} is therefore a genuine
constraint on the splitting rule and not a technical convenience. In particular, nothing
ensures it for the unconstrained CART criterion, whose cuts are meant to follow the
variations of $g$ and may produce elongated leaves; the rule of Example~\ref{ex:cart}
restricts the admissible cuts for this reason. The negative results of
\citet{cattaneo2022pointwise}, recalled in the introduction, point in the same direction:
for trees grown by adaptive recursive partitioning, polynomial rates in uniform norm may
be lost, even after pruning, whereas when \ref{cond:R}, \ref{cond:large} and \ref{cond:S}
hold at every point, which constrains all the leaves whatever the splitting rule,
Theorem~\ref{thm:supnorm} and Corollary~\ref{cor:supnorm} guarantee the minimax rate in
sup norm.

Together, \ref{cond:large} and \ref{cond:S} say that the leaf containing $x$ carries
between $\gamma\Lamz$ and $c_n\Lamz$ bootstrap points, that is, of order $\log n$
for bounded $c_n$: since $\gamma>8$ and $\Lamz\ge2d\log(2n+1)$, more than $16d\log(2n+1)$
of them. A few comments are in order. First, \ref{cond:large} and \ref{cond:S} are used
only through the lower and upper bounds they provide for $P_n(\cell)$ and $P(\cell)$;
they could be dispensed with, at the price of keeping $\min_k nP_n(\cell)$ and
$\max_k P^{(k*)}_m(\cell)$ in the statements. Second, these two conditions, hence the estimator itself, depend on the
confidence level $\delta$ through $\Lamz$, but not on the number of trees; taking
$\delta=n^{-2}$ removes the dependence on $\delta$, as explained in the paragraph
\emph{A fully specified estimator} at the end of Section~\ref{sec:results}. Third, a rule enforcing them on all its leaves by binary splits, as is natural for a
forest grown once and then used at every point $x$, needs essentially $c_n\ge2\gamma$: a
node carrying between $c_n\Lamz$ and $2\gamma\Lamz$ bootstrap points could otherwise
neither be a leaf nor be split. Moreover, since a bootstrap sample may contain several
copies of an observation, a prescribed count cannot always be reached exactly.

Two examples in Section~\ref{sec:results} show that these conditions are not vacuous.
Example~\ref{ex:grid} exhibits a partition satisfying \ref{cond:R}, \ref{cond:large} and
\ref{cond:S} with high probability; it does not look at the data, so it only shows their
compatibility for rules for which, as explained after Proposition~\ref{prop:properties},
the second bootstrap is not needed. Example~\ref{ex:cart} treats a rule that looks at the
responses: each split is chosen, by any criterion computed on the construction sample,
such as the variance reduction of CART, among the cuts of a side of length at least
$h_+(V)/2$ located in the middle third of that side, and a cell is split as long as it
carries more than $c_n\Lamz$ construction points. When $S_X$ is a cube, the constraint on
the cuts bounds the aspect ratio of every cell by $6$, whatever the data, in the spirit
of the trees proposed in \citet{bettinger2026revisiting}, and the stopping rule yields
\ref{cond:large} and \ref{cond:S} with high probability when the density is also bounded
from above.

%==============================================================================
\section{Main results}\label{sec:results}
%==============================================================================

The starting point of the analysis is the exact description of the law of the prediction
attached to a single tree. It rests on an elementary first-hit property, recalled as
Lemma~\ref{lem:firsthit} in Appendix~\ref{app:aux} and applied conditionally on
$\cF$, that is, for a frozen cell and an independent prediction sample.

\begin{proposition}\label{prop:properties}
Let $x\in S_X$ and assume $P_n(\cell)>0$ for all $k$. Conditionally on $\cF$:
\begin{enumerate}[label=(\roman*),leftmargin=*]
\item the pairs $(\cX^{**}_k(x),\cY^{**}_k(x))$, $k=1,\dots,K$, are independent; in
      particular, so are the variables $\cE^{**}_1(x),\dots,\cE^{**}_K(x)$;
\item for each $k$, $\cY^{**}_k(x)\sim\hat P_k(\cdot\mid x)$ and
      $\cE^{**}_k(x)\sim\hat P^{\varepsilon}_k(\cdot\mid x)$;
\item $\cX^{**}_k(x)\in\cell$ and
      $\cY^{**}_k(x)=g(\cX^{**}_k(x))+\cE^{**}_k(x)$.
\end{enumerate}
\end{proposition}

This is where the second bootstrap pays
off. Had the prediction been made with the sample that grew the cell, as in
$\gbag$, and had the splitting rule looked at the responses, the responses averaged
inside the leaf would be those that the rule selected, and their conditional law would
depend on the tree in an intractable way; for rules that only look at the $X$'s, this
difficulty disappears, since $\gbag(x)$ is then, conditionally on the $X_i$, on
the bootstrap indices and on $\xi_1,\dots,\xi_K$, an affine function of independent
residuals. Here, in contrast,
the prediction is a uniform
draw among the original observations lying in the cell, whatever the cell is, and the
law of a base predictor is known exactly and is the same object $\hat P_k(\cdot\mid x)$
for every splitting rule. Note also that the requirement $P_n(\cell)>0$ is met on
$\Omega_0$: a bootstrap point lying in a cell is a copy of an original observation lying
in that cell. What Lemma~\ref{lem:boot_lower} below adds, and what the proofs really
use, is a quantitative lower bound: with probability at least $1-\delta$, on
$\Omega_0$, one has $P_n(\cell)\ge(1-\sqrt{8/\gamma})P^{(k*)}_m(\cell)$ for every
$k$. Since the in-bag observations lying in the cell are at most $mP^{(k*)}_m(\cell)$,
the observation drawn by the $k$-th tree is then in-bag, so that its response was used to
grow the tree, with conditional probability at most
\[
\frac{mP^{(k*)}_m(\cell)}{nP_n(\cell)}\ \le\ \frac{m/n}{1-\sqrt{8/\gamma}} ;
\]
this is the precise sense in which the two bootstrap samples are separated, and it is
what Proposition~\ref{prop:W} below exploits.

Proposition~\ref{prop:properties}(ii) also says how to compute $\gdb$: since
$\cY^{**}_k(x)$ is distributed as a uniform draw among the responses of the original
observations lying in $\cell$, the prediction sample need not be simulated at all. It
suffices, for each tree, to draw one observation uniformly among those falling in the
cell of $x$, which costs $O(1)$ once the list of the original observations of each leaf
has been formed, by passing the $n$ observations down the tree; this is an exact
equivalence, not an approximation. If instead the procedure is run literally, the number
of draws needed is geometric with parameter $P_n(\cell)$ by Lemma~\ref{lem:firsthit}, so
that on $\Omega_0$, with probability at least $1-\delta$ by Lemma~\ref{lem:boot_lower},
\[
\EE\big[N_k(x)\mid\cF\big]=\frac{1}{P_n(\cell)}
\ \le\ \frac{m}{\kappa_\gamma\,\Lamz}\,,
\]
that is, of order $m/\Lamz$ draws per tree.

Proposition~\ref{prop:properties}(iii) and \eqref{eq:dbrf} yield the decomposition
\begin{equation}\label{eq:decomp}
\gdb(x)-g(x) = \hat V+\hat W+\hat B,
\end{equation}
where
\begin{align*}
\hat V &= K^{-1}\sum_{k=1}^{K}
\left(\cE^{**}_k(x)-\int\varepsilon\,\hat P^{\varepsilon}_k(d\varepsilon\mid x)\right),\\
\hat W &= K^{-1}\sum_{k=1}^{K}\int\varepsilon\,\hat P^{\varepsilon}_k(d\varepsilon\mid x),\\
\hat B &= K^{-1}\sum_{k=1}^{K}\big(g(\cX^{**}_k(x))-g(x)\big).
\end{align*}
Similarly, the mean forest \eqref{eq:g2} satisfies
\begin{equation}\label{eq:decomp2}
\gmean(x)-g(x)=\hat W+\bar B,
\qquad
\bar B:=K^{-1}\sum_{k=1}^K
\frac{\sum_{i=1}^n\big(g(X_i)-g(x)\big)\ind_{\cell}(X_i)}{\sum_{i=1}^n\ind_{\cell}(X_i)},
\end{equation}
and Proposition~\ref{prop:properties} gives $\EE[\gdb(x)\mid\cF]=\gmean(x)$,
together with
\begin{equation}\label{eq:RB}
\EE\big[(\gdb(x)-g(x))^2\mid\cF\big]
=(\gmean(x)-g(x))^2+K^{-2}\sum_{k=1}^K\Var\big(\cY^{**}_k(x)\mid\cF\big):
\end{equation}
conditionally on $\cF$, the DBRF is a randomized version of $\gmean$, with a larger
quadratic risk. The three terms of \eqref{eq:decomp} have distinct natures. By
Proposition~\ref{prop:properties}, $\hat V$ is an average of $K$ centered, conditionally
independent random variables: it is the \emph{randomization} term, which measures the
noise introduced by the second bootstrap, and it is the term that benefits from a
large number of trees. The term $\hat W$ averages the local empirical means of the noise
over cells that are themselves data-dependent; it is the \emph{local noise} term, shared
by $\gdb$ and $\gmean$, and its control is the key step of the analysis.
Finally $\hat B$ and
$\bar B$ are \emph{bias}
terms, controlled by the diameters of the cells. We now bound the three terms
separately; the three propositions below are proved in Appendix~\ref{app:proofs}.

\begin{proposition}\label{prop:V}
Let $x\in S_X$, let $\delta\in(0,1/8)$, let $\cA$ be the class of axis-aligned rectangles
of $\RR^d$ and assume \ref{cond:E}. Then, conditionally on $(X_i)_{i=1,\dots,n}$,
with probability at least $1-6\delta$, on $\Omega_0$,
\[
|\hat V|\le
\sqrt{\frac{2\sigma^2\log(1/\delta)}{K}
\left(\frac{8\log\big(\cS_{\cA}(n)/\delta\big)}
{\sqrt{\dfrac{n}{m}\,\kappa_\gamma\,\Lamz}}+1\right)}
\ +\ \frac{\log(1/\delta)}{K}\sqrt{2\sigma^2\log(n/\delta)} .
\]
\end{proposition}

The bound is, up to the bracket, the Bernstein bound $\sigma\sqrt{2\log(1/\delta)/K}$
one would get for an average of $K$ independent variables with variance $\sigma^2$ and
sub-Gaussian tails. The two deviations from this ideal picture are instructive. The
first summand inside the bracket comes from the fact that the conditional variance of a
base predictor is not $\sigma^2$ but the empirical second moment of the residuals inside
the cell; controlling it uniformly over the cells costs a factor
$\log(\cS_{\cA}(n)/\delta)$, which is divided by the square root of the number
$(n/m)\kappa_\gamma\Lamz$ of observations per cell provided by \ref{cond:large}. This
summand is therefore of order $\sqrt{(m/n)\log n}$, and negligible as soon as $n/m$ grows
faster than $\log n$, which is the regime of interest. The second
term is the Bernstein residual, driven by the maximal noise
$\max_{i\le n}|\varepsilon_i|\lesssim\sigma\sqrt{\log n}$; it is of smaller order as soon
as $K\gg\log(1/\delta)\log(n/\delta)$.

\begin{proposition}\label{prop:W}
Let $x\in S_X$, let $\delta\in(0,1/3)$ and assume \ref{cond:E}. Then, with probability at
least $1-3\delta$, on $\Omega_0$,
\[
|\hat W|\ \le\ \sigma\sqrt{\frac{2m\log(2/\delta)}{n\,\kappa_\gamma\,\Lamz}}
\ +\ \frac{2\sigma}{\sqrt\gamma-2\sqrt2}\,\frac{m}{n} .
\]
\end{proposition}

The leading term is the bound one would get for a fixed cell carrying
$(n/m)\kappa_\gamma\Lamz$ observations, with $\log(2/\delta)$ in place of the logarithm
of the number of rectangles: the residuals of the out-of-bag observations of a leaf are,
conditionally on the covariates, independent of the leaf, so that they average out at
speed $\sqrt{m\log(2/\delta)/(n\Lamz)}$ without any uniformity over $\cA$. Bounding the
local mean over all the observations of the leaf uniformly over $\cA$, by
Lemma~\ref{lem:localnoise}, would instead put $\log(2\cS_{\cA}(n)/\delta)\asymp2d\log n$
in place of $\log(2/\delta)$, and lead to the rate $(\log n/n)^{1/(d+2)}$ in
Corollary~\ref{cor:rate} instead of $n^{-1/(d+2)}$. The dependence between cell and
responses is confined to the in-bag observations of the leaf, a fraction at most
$(m/n)/(1-\sqrt{8/\gamma})$ of it, which produce the second term. Its ratio to the
first term is $\sqrt{2m\Lamz/((1-\sqrt{8/\gamma})\,n\log(2/\delta))}$, so that, at a
fixed level $\delta$, it is negligible if and only if $m\Lamz/n\to0$, whatever $\gamma$.
The bound does not decrease with $K$: the local means are attached to
the same data for every tree, and the proof controls them tree by tree. Finally, the
constants decrease with the largeness constant $\gamma$, that is, with the number of
points required in the leaf; this gain is not free, since \ref{cond:S} imposes
$c_n>\gamma$ and the constant of the bias bound below grows with $c_n$.

\begin{proposition}\label{prop:B}
Let $x\in S_X$, let $\delta\in(0,1/2)$ and assume \ref{cond:X} and \ref{cond:L}. Then,
with probability at least $1-2\delta$, on $\Omega_0$,
\[
\max\big(|\hat B|,|\bar B|\big)\ \le\ L\beta\sqrt{d}\left(\frac{7c_n\,\Lamz}{mb}\right)^{1/d} .
\]
\end{proposition}

The bias is governed by the diameters of the cells alone, through a chain of four
inequalities: the stopping rule \ref{cond:S} bounds the
bootstrap mass of the leaf, two Vapnik inequalities, which use that the cells are
rectangles, transfer this bound from $P^{(k*)}_m$ to $P_n$ and then to $P$, the lower
bound on the density in \ref{cond:X} turns it into a bound on the volume
of the leaf within $S_X$, and the regularity condition \ref{cond:R} turns the volume into
a bound on the diameter. Each of these four steps is where a structural assumption
enters. The resulting rate $(c_n\Lamz/m)^{1/d}$ is the usual bias of a partitioning
estimator whose cells carry a mass of order $c_n\Lamz/m$; it decreases with $m$, in
opposition to Proposition~\ref{prop:W}, and it does not depend on $K$. Note finally that
the bias is an average over the trees, so that only the average shape factor of the
leaves enters, through \ref{cond:R}: this is the one place where aggregation helps beyond
the randomization noise.

Summing the three bounds gives our main result.

\begin{theorem}\label{thm:main}
Let $x\in S_X$, let $\delta\in(0,1/11)$ and assume \ref{cond:X}, \ref{cond:E} and
\ref{cond:L}. Let
\begin{align*}
\Delta_n\ :=\ &
\sqrt{\frac{2\sigma^2\log(1/\delta)}{K}
\left(\frac{8\,\Lamz}{\sqrt{\dfrac{n}{m}\,\kappa_\gamma\,\Lamz}}+1\right)}
+\frac{\log(1/\delta)}{K}\sqrt{2\sigma^2\log(n/\delta)}\\[2pt]
&+\sigma\sqrt{\frac{2m\log(2/\delta)}{n\,\kappa_\gamma\,\Lamz}}
+\frac{2\sigma}{\sqrt\gamma-2\sqrt2}\,\frac{m}{n}
+L\beta\sqrt{d}\left(\frac{7c_n\,\Lamz}{mb}\right)^{1/d} ,
\end{align*}
and let $\Delta'_n$ be the sum of the last three terms of $\Delta_n$. Then $\gdb(x)$ is almost
surely well defined on $\Omega_0$, and
\[
\PP\Big(\Omega_0\cap\big\{|\gdb(x)-g(x)|>\Delta_n\big\}\Big)\ \le\ 11\delta,
\qquad
\PP\Big(\Omega_0\cap\big\{|\gmean(x)-g(x)|>\Delta'_n\big\}\Big)\ \le\ 5\delta .
\]
In particular, $|\gdb(x)-g(x)|\le \Delta_n$ with probability at least
$1-11\delta-\PP(\Omega_0^c)$.
\end{theorem}

The bound is non-asymptotic, and holds at a fixed $x$, for any $m\le n$, any
$K\le4(2n+1)^{2d}/\delta$ and any splitting rule; the rule only enters through the event
$\Omega_0$, and when it enforces \ref{cond:R}, \ref{cond:large} and \ref{cond:S}, the
bound holds with probability at least $1-11\delta$. Its first two terms decrease with $K$
and the others do not depend on $K$: within the range $K\le4(2n+1)^{2d}/\delta$ fixed in
Section~\ref{sec:assumptions}, far beyond the size of any practical forest, adding trees
can only improve the bound, the only price being computational. The first, third and
fourth terms increase with $m$, the first through its bracket,
and the fifth decreases with $m$, so that $m$ is the parameter that has to be tuned.
Balancing the third and the fifth, and then choosing $K$ so that the randomization term
matches the resulting rate, gives the following corollary.

\begin{corollary}\label{cor:rate}
Let $x\in S_X$, let $\delta\in(0,1/11)$ be fixed and assume \ref{cond:X},
\ref{cond:E} and \ref{cond:L}, together with $c_n(\log n)^{d+2}/n\to0$ as $n\to\infty$.
Let
\[
r_n=\left(\frac{c_n\log(2/\delta)}{n}\right)^{\frac{1}{d+2}}
\]
and choose
\[
m = \Lamz\,c_n^{\frac{2}{d+2}}\left(\frac{n}{\log(2/\delta)}\right)^{\frac{d}{d+2}},
\qquad
K = r_n^{-2}\log(1/\delta),
\]
assumed to be integers, as we may up to rounding, which only affects numerical
constants. Let
\[
C = 2\sigma+\frac{2\sigma}{\sqrt{\kappa_\gamma}}
+L\beta\sqrt{2d}\left(\frac{7}{b}\right)^{1/d} .
\]
Then, for $n$ large enough,
\[
\PP\Big(\Omega_0\cap\big\{|\gdb(x)-g(x)|>C\,r_n\big\}\Big)\ \le\ 11\delta .
\]
Moreover, for the same $m$ and for every $K\le4(2n+1)^{2d}/\delta$, including $K=1$,
the mean forest satisfies, for $n$ large enough,
\[
\PP\Big(\Omega_0\cap\big\{|\gmean(x)-g(x)|>C'\,r_n\big\}\Big)\ \le\ 5\delta ,
\qquad
C' = \frac{2\sigma}{\sqrt{\kappa_\gamma}}
+L\beta\sqrt{2d}\left(\frac{7}{b}\right)^{1/d} .
\]
The thresholds on $n$ only depend on $d$, $\gamma$, $\delta$ and the sequence $(c_n)$,
and $C$ and $C'$ depend on the distribution of the data only through $\sigma$, $L$ and
$b$: both bounds are uniform over the distributions satisfying \ref{cond:X}, \ref{cond:E} and
\ref{cond:L} with given constants.
\end{corollary}

For a fixed confidence level and a bounded sequence $(c_n)$, the rate is $n^{-1/(d+2)}$;
by \citet{stone1980optimal} this is the optimal pointwise
rate over Lipschitz regression functions in dimension $d$, and a growing $c_n$ only costs
the factor $c_n^{1/(d+2)}$. The two estimators thus attain the same rate $r_n$, up to
the constant: $\gdb$ with the above choice of $K$, and $\gmean$ for every $K$,
with the smaller constant $C'=C-2\sigma$, the difference being the price of the
randomization noise $\hat V$; this price does not depend on $\delta$.

The tuning calls for some comments. The choice
$m\asymp n^{d/(d+2)}\log n$ is a genuine deviation from Breiman's $m=n$, which becomes
milder as the dimension grows. It is dictated by the balance between bias and noise,
the leaves carrying of order $\Lamz$ construction points, and it gives
$m\Lamz/n=\Lamz^2r_n^2/\log(2/\delta)\to0$, so that the in-bag term of
Proposition~\ref{prop:W} is negligible (see the comment after that proposition); the same regime
$m/n\to0$ is the one in which the bagged nearest neighbor rule is analyzed
\citep{biau2010layered,biau2010rate}. For $\gdb$, the number of trees is tied to $n$
only through the requirement that $K^{-1/2}$ be of the order of the final rate, the
factor $\log(1/\delta)$ in $K$ making the price of the randomization a constant
independent of $\delta$: any larger $K$ works, up to $4(2n+1)^{2d}/\delta$. With these
choices, $Km=n\Lamz\log(1/\delta)/\log(2/\delta)$, of order $n\log n$ at a fixed level
$\delta$: the trees altogether use of order $\log n$ bootstrap draws per observation.

The constants of Theorem~\ref{thm:main} and Corollary~\ref{cor:rate} are explicit, but
they have not been optimized, and the regime they describe is asymptotic. Since
$c_n>\gamma>8$ and $m$ carries the factor $\Lamz\ge2d\log(2n+1)$, the constraint
$m\le n$ alone requires a large sample: for $\delta=0.05$ and whatever $c_n$, it fails
for $n$ below about $3\times10^2$ when $d=1$ and $2.5\times10^7$ when $d=5$. These
results should therefore be read as statements on rates; we make no claim on the
sharpness of the numerical constants.

\subsection*{Estimation in sup norm}

Theorem~\ref{thm:main} and Corollary~\ref{cor:rate} hold at a fixed point $x$. The same
tools give a bound that holds simultaneously at every $x\in S_X$, provided the
conditions on the leaves hold at every point. We write $\Omega_\infty$ for the event on
which \ref{cond:R}, \ref{cond:large} and \ref{cond:S} hold at every $x\in S_X$: every
leaf that meets $S_X$ carries between $\gamma\Lamz$ and $c_n\Lamz$ construction points,
and
\[
\sup_{x\in S_X}\ \frac1K\sum_{k=1}^K\rho\big(\cell\cap S_X\big)\ \le\ \beta .
\]
This event belongs to $\cF$, the supremum being a maximum over finitely many
configurations of leaves (see the proof of Theorem~\ref{thm:supnorm}).
Examples~\ref{ex:grid} and~\ref{ex:cart} below establish the three conditions for every
tree and every query point, so that $\PP(\Omega_\infty^c)\le2\delta$ and
$\PP(\Omega_\infty^c)\le4\delta$ respectively. On $\Omega_\infty$, every leaf meeting
$S_X$ contains original observations, so that the mean forest $\gmean$ is defined on
the whole of $S_X$. So is the double bootstrap random forest: the prediction samples do
not depend on $x$, so that Definition~\ref{def:dbrf} defines $\gdb(x)$ at every $x$
simultaneously, all the points of a leaf sharing the same draw within a tree.

\begin{theorem}\label{thm:supnorm}
Let $\delta\in(0,1/9)$ and assume \ref{cond:X}, \ref{cond:E} and \ref{cond:L}. Let
\[
\bar\Delta'_n:=\sigma\sqrt{\frac{2m}{n\,\kappa_\gamma}}
+L\beta\sqrt{d}\left(\frac{7c_n\,\Lamz}{mb}\right)^{1/d} .
\]
Then
\[
\PP\Big(\Omega_\infty\cap\Big\{\sup_{x\in S_X}\big|\gmean(x)-g(x)\big|>\bar\Delta'_n\Big\}\Big)
\ \le\ 4\delta .
\]
Moreover, let $\tau_\infty:=\log\big((Km)^d/\delta\big)$ and
\[
\bar\Delta^V_n:=\sqrt{\frac{2\sigma^2\tau_\infty}{K}
\left(\frac{8\,\Lamz}{\sqrt{\dfrac{n}{m}\,\kappa_\gamma\,\Lamz}}+1\right)}
+\frac{\tau_\infty}{K}\sqrt{2\sigma^2\log(n/\delta)} .
\]
Then
\[
\PP\Big(\Omega_\infty\cap\Big\{\sup_{x\in S_X}\big|\gdb(x)-g(x)\big|
>\bar\Delta^V_n+\bar\Delta'_n\Big\}\Big)\ \le\ 9\delta .
\]
\end{theorem}

Two changes occur with respect to Theorem~\ref{thm:main}. First, the local noise is
controlled by Lemma~\ref{lem:localnoise}, uniformly over all the rectangles and over all
the observations of each leaf, in-bag ones included: the in-bag term of
Proposition~\ref{prop:W} disappears, but the noise term
$\sigma\sqrt{2m/(n\kappa_\gamma)}$ exceeds the leading term of
Proposition~\ref{prop:W} by the factor $\sqrt{\Lamz/\log(2/\delta)}$, that is, by the
square root of the logarithm of the number of rectangles. Second, the randomization
term is controlled simultaneously at all the configurations of leaves met by $S_X$, at
most $(Km)^d$ of them, which replaces $\log(1/\delta)$ with $\tau_\infty$ in
Proposition~\ref{prop:V}. The bias term is unchanged, its control being already uniform
over the cells. Balancing the noise and the bias gives the following rates.

\begin{corollary}\label{cor:supnorm}
Let $\delta\in(0,1/9)$ be fixed and assume \ref{cond:X}, \ref{cond:E} and \ref{cond:L}.
Assume moreover that the sequence $(c_n)$ satisfies $c_n(\log n)^{(d+4)/2}/n\to0$ as
$n\to\infty$, and let
\[
s_n=\left(\frac{c_n\,\Lamz}{n}\right)^{\frac{1}{d+2}}
\]
and choose
\[
m=n\,s_n^2=\big(c_n\,\Lamz\big)^{\frac{2}{d+2}}\,n^{\frac{d}{d+2}},
\qquad
K=\Lamz\,s_n^{-2},
\]
assumed to be integers, as we may up to rounding, which only affects numerical
constants. Let
\[
\bar C'=\sigma\sqrt{\frac{2}{\kappa_\gamma}}+L\beta\sqrt d\left(\frac7b\right)^{1/d}
\qquad\text{and}\qquad
\bar C=2\sigma+\bar C' .
\]
Then, for $n$ large enough,
\[
\PP\Big(\Omega_\infty\cap\Big\{\sup_{x\in S_X}\big|\gdb(x)-g(x)\big|>\bar C\,s_n\Big\}\Big)
\ \le\ 9\delta ,
\]
and, for the same $m$ and every $K\le4(2n+1)^{2d}/\delta$,
\[
\PP\Big(\Omega_\infty\cap\Big\{\sup_{x\in S_X}\big|\gmean(x)-g(x)\big|>\bar C'\,s_n\Big\}\Big)
\ \le\ 4\delta .
\]
The thresholds on $n$ only depend on $d$, $\gamma$, $\delta$ and the sequence $(c_n)$.
\end{corollary}

For a fixed confidence level and a bounded sequence $(c_n)$, one has $\Lamz\asymp\log n$,
hence $s_n\asymp(\log n/n)^{1/(d+2)}$; by \citet{stone1982optimal}, this is the optimal rate of
convergence in sup norm over Lipschitz regression functions. In particular, the first
bound of Theorem~\ref{thm:supnorm} uses neither the second bootstrap nor the
in-bag/out-of-bag split, and holds whatever the use of the responses in the splits. Two further
differences with Corollary~\ref{cor:rate} are
worth noting. The choice $m=ns_n^2$ is smaller than the pointwise one by a factor of
order $(\Lamz/\log(2/\delta))^{d/(d+2)}$, so that the leaves are larger. And
$\gdb$ needs $K=\Lamz s_n^{-2}$ trees, that is, $\Lamz$ times the inverse squared
rate instead of $\log(1/\delta)$ times it, to pay for the union bound over the
configurations of leaves. Finally, the integrated squared error being bounded by the
square of the sup-norm error, both forests attain, with the same probabilities, the
integrated rate $n^{-2/(d+2)}$ up to the factor $(\log n)^{2/(d+2)}$.

\subsection*{Examples}

The conditions bearing on the tree are compatible, and the rate above is attained by
explicit partitions, as the two following examples show: the first one ignores the data,
the second one chooses its cuts with the responses.

\begin{example}[A regular grid satisfying the three conditions]\label{ex:grid}
Assume, for this example only, that $S_X=[0,1]^d$, that the density is bounded from above
as well as from below, $b\le f_X\le M$ on $[0,1]^d$, so that $b\le1\le M$, and that
$\delta\in(0,1/13)$. Set
\[
\theta:=\frac{48\cdot2^d}{b}
\qquad\text{and}\qquad
q:=\Big\lceil\Big(\frac{m}{\theta\Lamz}\Big)^{1/d}\Big\rceil ,
\]
and let every tree use the regular grid of the $q^d$ cubes of side $1/q$, which is
obtained from $[0,1]^d$ by axis-aligned splits and does not depend on the data. We claim
that, as soon as $m\ge\theta\Lamz$, conditions \ref{cond:R}, \ref{cond:large} and
\ref{cond:S} hold with probability at least $1-2\delta$, with
\[
\beta=1,\qquad\gamma=12\qquad\text{and}\qquad c_n=108\cdot2^d\,\frac Mb .
\]

Condition \ref{cond:R} is immediate, since every cell is a cube, whose shape factor
equals one. For the other two conditions, we first locate the masses of the cells. Since
$m\ge\theta\Lamz$, the number $(m/(\theta\Lamz))^{1/d}$ is at least one, so that $q$ lies
between this number and twice it, that is,
\[
\frac{\theta\Lamz}{2^dm}\ \le\ q^{-d}\ \le\ \frac{\theta\Lamz}{m} ;
\]
in particular, $q^d\le2^dm/(\theta\Lamz)=mb/(48\Lamz)\le m$, since $b\le1$ and
$\Lamz\ge1$. Every cell $V$ having volume $q^{-d}$, the
bounds on the density then give
\begin{equation}\label{eq:grid-mass}
48\,\Lamz\ \le\ m\,b\,q^{-d}\ \le\ m\,P(V)\ \le\ m\,M\,q^{-d}
\ \le\ 48\cdot2^d\,\frac Mb\,\Lamz .
\end{equation}
It remains to transfer these bounds from $P$ to the bootstrap measures, which we do in
two steps, by means of the multiplicative Chernoff bound
$\PP(|S-\mu|\ge\mu/2)\le2e^{-\mu/12}$, valid for any binomial variable $S$ with mean
$\mu$ \citep[see, e.g.,][]{hagerup1990guided}. First, $nP_n(V)$ is binomial with mean
$nP(V)\ge mP(V)\ge48\Lamz$, so that a union bound over the $q^d\le n$ cells, each of
which fails with probability at most $2e^{-nP(V)/12}\le2e^{-4\Lamz}$, shows that the
event
\[
E_1:=\Big\{\tfrac12P(V)\le P_n(V)\le\tfrac32P(V)\ \text{for every cell }V\Big\}
\]
has probability at least $1-2n\,e^{-4\Lamz}\ge1-\delta$, since
$e^{-\Lamz}=\delta/(4(2n+1)^{2d})$ gives $2n\,e^{-4\Lamz}\le2n\,e^{-\Lamz}\le\delta$. Second, conditionally on $\cD_n$, $mP^{(k*)}_m(V)$ is
binomial with mean $mP_n(V)$, which is at least $24\Lamz$ on $E_1$; a union bound over the
$q^d\le m$ cells and the $K\le4(2n+1)^{2d}/\delta$ trees, each pair failing with
conditional probability at most $2e^{-mP_n(V)/12}\le2e^{-2\Lamz}$ on $E_1$, shows that
the event
\[
E_2:=\Big\{\tfrac12P_n(V)\le P^{(k*)}_m(V)\le\tfrac32P_n(V)\ \text{for every }k\le K
\text{ and every cell }V\Big\}
\]
satisfies, since $m\le n$,
\[
\PP(E_1\cap E_2^c)\ \le\ 2mK\,e^{-2\Lamz}
\ \le\ 2n\cdot\frac{4(2n+1)^{2d}}{\delta}\cdot\frac{\delta^2}{16(2n+1)^{4d}}
\ =\ \frac{n\,\delta}{2(2n+1)^{2d}}\ \le\ \delta .
\] On $E_1\cap E_2$, which thus
has probability at least $1-2\delta$, \eqref{eq:grid-mass} gives, for every tree and every
cell,
\[
12\,\Lamz\ \le\ \frac m4\,P(V)\ \le\ m\,P^{(k*)}_m(V)\ \le\ \frac{9m}4\,P(V)
\ \le\ 108\cdot2^d\,\frac Mb\,\Lamz ,
\]
which proves the claim, for every query point $x$, and gives $\PP(\Omega_0^c)\le2\delta$.

Since $c_n$ is a constant, Corollary~\ref{cor:rate} applies. Its choices of $m$ and $K$ do
not depend on the partition, so that $m$, $K$ and finally $q$ are determined in this
order, without circularity, and $m\ge\theta\Lamz$ for $n$ large, since
$m\asymp n^{d/(d+2)}\log n$. For $n$ large enough, the double bootstrap random forest
grown on this grid therefore satisfies, with probability at least $1-13\delta$,
\[
|\gdb(x)-g(x)|\ \le\ C\left(\frac{c_n\log(2/\delta)}{n}\right)^{1/(d+2)}
\ \asymp\ n^{-1/(d+2)},
\]
with $\beta=1$ in the constant $C$, and the mean forest satisfies the same bound with
$C'$, with probability at least $1-7\delta$.

The partition being deterministic, $\gmean$ is here the regular histogram
estimator, which can also be analyzed directly. As the grid is the same for every tree,
all the cells $\cell$, $k\le K$, coincide with the cube $V_x$ containing $x$, and the
local noise term $\hat W$ is the mean of the $nP_n(V_x)$ residuals of the observations
lying in $V_x$. Conditionally on $X_1,\dots,X_n$, these residuals are independent and
sub-Gaussian with parameter $\sigma^2$, by \ref{cond:E}, so that $\hat W$ is sub-Gaussian
with parameter $\sigma^2/(nP_n(V_x))$; since moreover
$nP_n(V_x)\ge nP(V_x)/2\ge nbq^{-d}/2$ on $E_1$, we get, with probability at least
$1-\delta$, on $E_1$,
\[
|\hat W|\ \le\ \sigma\sqrt{\frac{2\log(2/\delta)}{nP_n(V_x)}}
\ \le\ 2\sigma\sqrt{\frac{\log(2/\delta)\,q^d}{nb}} ,
\]
while its bias is at most $L\sqrt d/q$; balancing the two gives the rate
$(\log(2/\delta)/n)^{1/(d+2)}$. Corollary~\ref{cor:rate} thus loses nothing, up to
constants, with respect to this direct analysis. Finally, the grid is deterministic and
identical for every tree,
which keeps the example short but makes the forest degenerate; any family of partitions
into rectangles with comparable side lengths and comparable masses can be treated in the
same way.
\end{example}

\begin{example}[A constrained CART-type forest satisfying the three conditions]\label{ex:cart}
Assume again, for this example only, that $S_X=[0,1]^d$ and $b\le f_X\le M$ on
$[0,1]^d$, and now that $\delta\in(0,1/15)$. Fix $\gamma>8$ and set
\[
c_n:=16+48(\gamma+5)\,\frac Mb ;
\]
for a cell $V$, write $\nu_k(V):=mP^{(k*)}_m(V)$ for the number of construction points of
the $k$-th tree lying in $V$, counted with multiplicity. Each tree is grown from the root
$[0,1]^d$, and a cell $V$ is split if and only if $\nu_k(V)>c_n\Lamz$. The cut is chosen
among the \emph{admissible} ones, namely the cuts orthogonal to a side of $V$ of length at
least $h_+(V)/2$ and located in the middle third of that side. Within this constraint,
the choice is free, provided it is measurable: it may use the construction sample, including its responses, as well
as the covariates $X_1,\dots,X_n$ and $\xi_k$, as allowed in Section~\ref{sec:framework},
for instance by maximizing the variance reduction of CART computed on the construction
sample, over coordinates preselected at random through $\xi_k$; when none of the preselected coordinates carries a
side of length at least $h_+(V)/2$, the preselection is ignored, an admissible cut always
existing on a longest side. Finally, as a safeguard, no cell is split beyond depth $m$.
We claim that, as soon as $m>c_n\Lamz$, conditions \ref{cond:R}, \ref{cond:large} and
\ref{cond:S} hold with probability at least $1-4\delta$, with $\beta=6$ and the above
values of $\gamma$ and $c_n$.

The admissible cuts control the geometry of the cells, whatever the data. If $V'$ is a
child of a cell $V$, obtained by cutting a side of length $\ell\ge h_+(V)/2$, the
corresponding side of $V'$ has length between $\ell/3$ and $2\ell/3$, while the other
sides are unchanged; hence
\[
h_+(V')\le h_+(V)
\qquad\text{and}\qquad
h_-(V')\ \ge\ \min\big(h_-(V),\ell/3\big)\ \ge\ \min\big(h_-(V),h_+(V)/6\big),
\]
so that $h_+(V')/h_-(V')\le\max\big(h_+(V)/h_-(V),6\big)$. Starting from the cube
$[0,1]^d$, every cell is thus a rectangle contained in $[0,1]^d$, with aspect ratio at
most $6$, whatever the data; since $\cell\cap S_X=\cell$ and
$\rho(V)\le h_+(V)/h_-(V)$, \ref{cond:R} holds surely with $\beta=6$. The same computation
shows that every child keeps at least a third of the volume of its parent. Finally, the
bounds below hold for all rectangles, and therefore apply to the cells, although these
depend on the data.

The counts of construction points are controlled through the two additive bounds
\eqref{eq:vapnik3} and \eqref{eq:vapnik4} of Lemma~\ref{lem:vapnik}, which we apply
twice. First, conditionally on $\cD_n$, the $k$-th construction
sample consists of $m$ independent draws from $P_n$, so that they apply with $Q=P_n$,
$Q_n=P^{(k*)}_m$, the sample size $m$ in place of $n$ and the level $\delta/K$. Since
$\cS_{\cA}(2m)\le(2m+1)^{2d}\le(2n+1)^{2d}$ and $\log K\le\Lamz$, the additive term is then
at most
\[
\frac4m\log\Big(\frac{4K\cS_{\cA}(2m)}{\delta}\Big)
\ \le\ \frac4m\big(\log K+\Lamz\big)\ \le\ \frac{8\Lamz}{m},
\]
and a union bound over $k\le K$ shows that each of the two inequalities
\[
P_n(A)\le2P^{(k*)}_m(A)+\frac{8\Lamz}{m}
\qquad\text{and}\qquad
P^{(k*)}_m(A)\le2P_n(A)+\frac{8\Lamz}{m}
\]
holds for every $k\le K$ and every rectangle $A$, with probability at least $1-\delta$,
conditionally on $\cD_n$ and hence also unconditionally. Second, the two bounds apply
with $Q=P$, $Q_n=P_n$ and the level $\delta$; the additive term is then
$(4/n)\log(4\cS_{\cA}(2n)/\delta)\le4\Lamz/n$, so that each of the two inequalities
\[
P(A)\le2P_n(A)+\frac{4\Lamz}{n}
\qquad\text{and}\qquad
P_n(A)\le2P(A)+\frac{4\Lamz}{n}
\]
holds for every rectangle $A$, with probability at least $1-\delta$. By a union bound,
these four inequalities hold simultaneously on an event $E$ of probability at least
$1-4\delta$. On $E$, chaining them and using $m\le n$ gives, for every $k\le K$ and every
rectangle $A$,
\begin{equation}\label{eq:cart-E}
\begin{aligned}
P(A)\ &\le\ 2P_n(A)+\frac{4\Lamz}{n}\ \le\ 4P^{(k*)}_m(A)+\frac{20\,\Lamz}{m},\\
P^{(k*)}_m(A)\ &\le\ 2P_n(A)+\frac{8\Lamz}{m}\ \le\ 4P(A)+\frac{16\,\Lamz}{m} .
\end{aligned}
\end{equation}

On $E$, consider a cell $V$ that is split, so that $\nu_k(V)>c_n\Lamz$, and one of its two
children $V'$. Since $V'$ keeps at least a third of the volume of $V$, and both lie in
$[0,1]^d$,
\[
P(V')\ \ge\ b\,\lambda(V')\ \ge\ \frac b3\,\lambda(V)\ \ge\ \frac{b}{3M}\,P(V).
\]
The second inequality of \eqref{eq:cart-E}, applied to $V$, gives
$mP(V)\ge(\nu_k(V)-16\Lamz)/4$, and the first one, applied to $V'$, gives
$\nu_k(V')\ge(mP(V')-20\Lamz)/4$; therefore, using also the previous display,
\begin{align*}
\nu_k(V')\ &\ge\ \frac{mP(V')-20\Lamz}{4}
\ \ge\ \frac14\Big(\frac{b}{3M}\,mP(V)-20\Lamz\Big)\\
&\ge\ \frac{b}{48M}\big(\nu_k(V)-16\Lamz\big)-5\Lamz
\ >\ \Big(\frac{b}{48M}(c_n-16)-5\Big)\Lamz\ =\ \gamma\Lamz ,
\end{align*}
the last equality because $b(c_n-16)/(48M)=\gamma+5$ by the choice of $c_n$. In words, on $E$, every child of a split cell carries more than
$\gamma\Lamz$ construction points. As the two children of a cell share its construction
points, each split decreases the count by more than $\gamma\Lamz\ge1$. A cell at depth $j\ge1$
thus carries fewer than $m-j\gamma\Lamz$ construction points, and more than $\gamma\Lamz$,
as the child of a split cell; hence $j<m/(\gamma\Lamz)<m$, and the safeguard is never
active. Every
leaf is therefore a cell that is not split, which carries at most $c_n\Lamz$ construction
points, and, the root being split, the child of a split cell, which carries more than
$\gamma\Lamz$ of them. This proves the claim, for every tree and every query point $x$,
and gives $\PP(\Omega_0^c)\le4\delta$.

Since $c_n$ is a constant larger than $\gamma$, the conditions of
Corollary~\ref{cor:rate} on $c_n$ hold, and $m$ and $K$ can be chosen as there,
independently of the rule; moreover $m>c_n\Lamz$ for $n$ large. The corollary then shows
that, for $n$ large enough and with probability at
least $1-15\delta$,
\[
|\gdb(x)-g(x)|\ \le\ C\left(\frac{c_n\log(2/\delta)}{n}\right)^{1/(d+2)}
\ \asymp\ n^{-1/(d+2)},
\]
with $\beta=6$ in the constant $C$, and that the mean forest satisfies the same bound with
$C'$, with probability at least $1-9\delta$.

Two remarks delimit what this example shows. First, the argument never uses the way the
cut is chosen among the admissible ones, so that the conclusion holds for any such
choice, including an adversarial one based on the responses of the construction sample:
the example is a worst-case statement over the admissible rules. It shows that the three
conditions are compatible with cuts that depend on the responses, which is the situation
in which the second bootstrap is needed to separate cells and predictions, but it shows
no benefit of adaptivity, in line with the comment on the splitting rule below. Second,
the rule uses the support $[0,1]^d$ and, through $\Lamz$, the level $\delta$, as the
conditions themselves do, and the ratio $M/b$ through $c_n$; taking instead $c_n$ of order
$\log n$, which exceeds $16+48(\gamma+5)M/b$ for $n$ large, dispenses with the knowledge
of $M/b$, at the price of the factor $(\log n)^{1/(d+2)}$, as discussed below.
\end{example}

\subsection*{Scope of the results}

We close this section with some comments on the scope of the results.

\paragraph{A fully specified estimator.}
Assumptions \ref{cond:large} and \ref{cond:S}, and the choices of $m$ and $K$ above, all
depend on the confidence level $\delta$: strictly speaking, Theorem~\ref{thm:main}
describes an estimator tuned to the level at which it is evaluated. Taking
$\delta=n^{-2}$ removes this dependence and yields a single, fully specified procedure.
The proof of Corollary~\ref{cor:rate} goes through, with $\log(1/\delta)=2\log n$,
$\log(n/\delta)=3\log n$, $\Lamz\asymp(2d+2)\log n$ and
$r_n\asymp(c_n\log n/n)^{1/(d+2)}$, under the slightly stronger condition
$c_n(\log n)^{d+3}/n\to0$. Indeed, this condition gives $\Lamz r_n\to0$, so that all the
conditions on $n$ used in the proof of Corollary~\ref{cor:rate} still hold for $n$ large;
and since $C$ and $C'$ do not depend on $\delta$, the level only enters the bound through
$r_n$, the number of trees $K=r_n^{-2}\log(1/\delta)=2r_n^{-2}\log n$ absorbing the rest.
With probability at least $1-11n^{-2}$, on $\Omega_0$,
\[
|\gdb(x)-g(x)|\ \le\ C\left(\frac{c_n\log(2n^2)}{n}\right)^{1/(d+2)},
\]
which is minimax optimal up to the factor $(\log n)^{1/(d+2)}$.

\paragraph{Almost sure rates.}
The fully specified version yields almost sure rates as soon as the events
$\Omega_{0,n}$, defined as $\Omega_0$ with $\delta=n^{-2}$, satisfy
$\sum_n\PP(\Omega_{0,n}^c)<\infty$. This is the case when the splitting rule enforces
\ref{cond:R}, \ref{cond:large} and \ref{cond:S} on all its leaves, so that
$\Omega_{0,n}$ is the whole space, and in Examples~\ref{ex:grid} and~\ref{ex:cart}, where
$\PP(\Omega_{0,n}^c)$ is at most $2n^{-2}$ and $4n^{-2}$ respectively. Assume that the data are the first $n$ terms of a
sequence $(X_i,Y_i)_{i\ge1}$ and that the bootstrap samples are drawn afresh for each
$n$, all on the same probability space; no independence across $n$ is needed. By the
previous comment, the probability that $\Omega_{0,n}$ holds while
$|\gdb(x)-g(x)|$ exceeds $C(c_n\log(2n^2)/n)^{1/(d+2)}$ is at most $11n^{-2}$ for
$n$ large enough, hence summable, and the Borel--Cantelli lemma yields that, almost
surely, for $n$ large enough,
\[
|\gdb(x)-g(x)|\ \le\ C\left(\frac{c_n\log(2n^2)}{n}\right)^{1/(d+2)}
\]
under the condition $c_n(\log n)^{d+3}/n\to0$, and likewise, under the condition of
Corollary~\ref{cor:rate} (for $\gmean$, its proof only uses $m\le n$ and
$\Lamz r_n/\log(2/\delta)\to0$, and $r_n\to0$ suffices since $\Lamz/\log(2/\delta)$
remains bounded when $\delta=n^{-2}$),
\[
|\gmean(x)-g(x)|\ \le\ C'\left(\frac{c_n\log(2n^2)}{n}\right)^{1/(d+2)},
\]
since neither $C$ nor $C'$ depends on $\delta$. Both estimators therefore attain, almost
surely, the rate $(c_n\log n/n)^{1/(d+2)}$; for $\gdb$, this uses the number of
trees of Corollary~\ref{cor:rate}, namely $K=r_n^{-2}\log(1/\delta_n)$, which is of order
$r_n^{-2}\log n$. The logarithmic factor is the price of
summability: the sequence $(\delta_n)$ has to be summable, which forces
$\log(1/\delta_n)\gtrsim\log n$.

\paragraph{A logarithmic stopping constant.}
Corollary~\ref{cor:rate} allows the constant $c_n$ of \ref{cond:S} to grow with $n$, as
long as $c_n(\log n)^{d+2}/n\to0$, at the price of the factor $c_n^{1/(d+2)}$ in the
rate. Taking $c_n$ of order $\log n$ satisfies this condition and gives, at a fixed
level $\delta$,
\[
r_n=\left(\frac{c_n\log(2/\delta)}{n}\right)^{1/(d+2)}
\asymp\left(\frac{\log n}{n}\right)^{1/(d+2)},
\]
that is, the minimax rate $n^{-1/(d+2)}$ up to the factor $(\log n)^{1/(d+2)}$, for
$\gdb$ with the choice of $K$ of Corollary~\ref{cor:rate} and for $\gmean$ with
any $K$. This choice relaxes \ref{cond:S}, since the leaf containing $x$ may then carry
up to order $(\log n)^2$ bootstrap points, and it dispenses with tuning $c_n$ to
constants that are unknown or awkward to enforce: for $n$ large enough, $\log n$
exceeds the lower bound $2\gamma$ needed by a rule that enforces \ref{cond:large} and
\ref{cond:S} by binary splits, as well as the constants $108\cdot2^dM/b$ and
$16+48(\gamma+5)M/b$ of Examples~\ref{ex:grid} and~\ref{ex:cart}, which depend on the
bounds $b$ and $M$ of the density. With
$\delta=n^{-2}$, the condition $c_n(\log n)^{d+3}/n\to0$ of the fully specified version
still holds, and the bounds of the two previous comments remain minimax up to
logarithmic factors, with $r_n\asymp((\log n)^2/n)^{1/(d+2)}$.

\paragraph{The splitting rule enters only through the cells.}
Nowhere in the proofs is the way the splits are chosen used: the tree enters only
through \ref{cond:R}, \ref{cond:large} and \ref{cond:S}, which constrain the shape of the
leaf containing $x$ and the number of points it carries, and through the fact that each
partition may use all the covariates but, among the responses, only those of its own
construction sample. This has a welcome consequence and a
limitation. The consequence is that Theorem~\ref{thm:main} holds verbatim for every
splitting rule, on the event where these three conditions hold, whether it looks at the
responses, as CART does, or ignores them, as purely random trees do. The limitation is
that the bound is then the same for all of them: the deterministic grid of
Example~\ref{ex:grid} receives exactly the guarantee that the constrained CART-type forest of
Example~\ref{ex:cart} receives, so
that the result cannot account for what an adaptive rule is supposed to buy. This is most
visible in the bias term, which is controlled by the diameter of the cell alone: nothing
in the analysis rewards a rule that cuts along the directions in which $g$ varies. Which
constructions satisfy \ref{cond:R} is a separate question, discussed in
Section~\ref{sec:assumptions}.

\paragraph{Subsampling without replacement.}
Drawing the construction samples with replacement is a choice of fidelity to Breiman's
algorithm, not a technical necessity. Suppose instead that each tree is grown on $m$
observations drawn without replacement, the set $B_k$ of their indices being uniformly
distributed among the subsets of size $m$ of $\{1,\dots,n\}$ and independent of $\cD_n$.
Proposition~\ref{prop:properties} only involves the prediction samples and is unchanged.
The proof of Proposition~\ref{prop:W} only uses the independence between $B_k$ and
$\cD_n$, which makes the out-of-bag responses independent of the leaf conditionally on
the covariates, and the bound $\#J^{\mathrm{in}}_k\le mP^{(k*)}_m(\cell)$ on the number of
in-bag observations of the leaf, which becomes an equality: it applies verbatim, with an
in-bag fraction of order $m/n$ as before. The only steps that use the replacement are
those that compare the construction measure $P^{(k*)}_m$ with $P_n$, namely
Lemma~\ref{lem:boot_lower}, the first application of \eqref{eq:vapnik3} in the proof of
Proposition~\ref{prop:B} and the bounds on $mP^{(k*)}_m$ in the examples. Conditionally
on $\cD_n$, these comparisons only involve the at most $\cS_{\cA}(n)$ traces of the
rectangles on the sample, and the number of subsampled observations in each trace is
hypergeometric. By the comparison of \citet[Theorem~4]{hoeffding1963probability}, the
multiplicative Chernoff bounds of the binomial distribution still hold, and a union bound
over the traces gives the required relative inequalities, up to numerical constants.
With these changes, the arguments behind Theorems~\ref{thm:main} and~\ref{thm:supnorm}
and their corollaries carry over, with different numerical constants, to forests grown on
subsamples without replacement, the sampling scheme of the median forests of
\citet{duroux2018impact} and of the honest forests of \citet{wager2018estimation}, as
soon as their leaves satisfy \ref{cond:R}, \ref{cond:large} and \ref{cond:S}; we do not
write the details.

\paragraph{Aggregation is not variance reduction.}
The only place where $K$ enters the bound favorably is $\hat V$, through Bernstein's
inequality applied to conditionally independent variables. The local noise term is
controlled tree by tree, so that the bound does not improve when the trees decorrelate.
Quantifying the benefit of
aggregation for the local noise would require a different treatment of $\hat W$.

\paragraph{A single tree suffices under \ref{cond:L}.}
The previous comment has a consequence worth stating explicitly. Since $\Delta'_n$ does not
depend on $K$, the bound of Theorem~\ref{thm:main} on $\gmean$ already holds for
$K=1$, that is, for a single tree built on one bootstrap sample of size $m$ and predicting
by the mean response of all the observations of its leaf; with $m$ chosen as in
Corollary~\ref{cor:rate}, such a tree reaches the rate $r_n$, provided that its own leaf
satisfies \ref{cond:R}. The quantitative role of the forest in Theorem~\ref{thm:main} is
therefore limited to the randomization term $\hat V$ of $\gdb$ and to the averaged
form of \ref{cond:R}, which only constrains the shape factor of the leaves on average.
This is not an artifact of the proof: under \ref{cond:L}, a single tree with suitably
sized leaves is already minimax optimal, so that no aggregation can improve the rate.
The benefit of aggregation for the estimation of the mean is to be sought under higher
smoothness. A tree predicts by a constant on its leaf, so that its bias is of the order of
the diameter of the leaf as soon as $\nabla g(x)\neq0$ and $x$ is not close to the
barycenter of the leaf, however smooth $g$ may be; averaging partitions in which $x$ occupies varying
positions can cancel this first-order term. This mechanism underlies the bias reduction
of infinite purely random forests established by \citet{arlot2014analysis}, and the
result of \citet{minimaxmondrian}, who show that Mondrian forests are minimax optimal
for regression functions with Lipschitz gradient, a property that single Mondrian trees
do not share. We return to this point in Section~\ref{sec:discussion}.

%==============================================================================
\section{Discussion and perspectives}\label{sec:discussion}
%==============================================================================

\paragraph{Which estimator to use.}
For the estimation of $g(x)$, the mean forest should be preferred: by \eqref{eq:RB},
$\gmean$ has a smaller conditional quadratic risk than $\gdb$ for every $K$, and
Theorem~\ref{thm:main} gives it a smaller bound, valid with probability at least
$1-5\delta$ instead of $1-11\delta$, without any lower bound on $K$. Nor does the DBRF
bring a computational gain over the mean forest. Run literally, the $k$-th tree needs
$N_k(x)$ draws of indices to predict at $x$, and $\EE[N_k(x)\mid\cF]=1/P_n(\cell)$ is of
order $m/\Lamz$ when $c_n$ is bounded: the upper bound was given after
Proposition~\ref{prop:properties}, and the lower bound $m/((8+2c_n)\Lamz)$ follows from
\ref{cond:S} and from the inequality $P_n(A)\le8\Lamz/m+2P^{(k*)}_m(A)$ of the proof of
Proposition~\ref{prop:B}. With the choices of Corollary~\ref{cor:rate}, $Km/\Lamz$ is of
order $n$, so that the $K$ trees use of order $n$ draws for a single prediction: this is
the cost of one scan of the data, which is all that a single tree of the mean forest
requires to attain the same rate. The
interest of $\gdb$ lies elsewhere. First, the conditional law of each $\cY^{**}_k(x)$ is $\hat
P_k(\cdot\mid x)$, so that the empirical distribution of the $K$ responses $\cY^{**}_k(x)$
approximates the mixture $K^{-1}\sum_k\hat P_k(\cdot\mid x)$ carried by the forest: these
predictions are Monte Carlo draws from a forest-based estimate of the conditional
distribution of $Y$ given $X=x$, which suggests applications to distributional
prediction, for instance through their empirical quantiles. These draws are also cheap
to store. Since the prediction samples do not depend on $x$, each tree of $\gdb$ amounts
to a partition together with a single response per leaf, drawn uniformly among the
observations of the leaf, whereas the estimator of quantile regression forests requires
knowing, in every tree, the leaf of each of the $n$ observations. The memory is thus
divided by the average number of observations per leaf, which is of order $n^{2/(d+2)}$
for the choices of Corollary~\ref{cor:rate}, and the quantiles at $x$ are computed from
$K$ numbers. The R packages \texttt{quantregForest} \citep{meinshausen2017quantregforest},
since version~1.3, and \texttt{ranger} \citep{wright2017ranger} implement quantile
regression forests in this way. Their default trees, grown on $n$ draws with replacement
down to leaves of a few points, do not satisfy \ref{cond:large}, and nothing in these
packages enforces \ref{cond:R}: our results cover them only when $m$ and the leaves are
tuned as in Corollary~\ref{cor:rate} and the cells are shape-regular. Moreover, nothing
in the present analysis shows that the forest-based estimate is consistent for
the conditional
distribution, nor that such quantiles yield prediction intervals with a valid coverage:
our assumptions bear on the regression function $g$ and on a sub-Gaussian noise, and do
not control how the whole conditional distribution of $Y$ varies with $X$ inside a cell,
which would require a regularity assumption on that distribution itself. For quantities
that are expectations under $\hat P_k(\cdot\mid x)$, the integrated version remains
preferable, by the same argument as for the mean. Second, the analysis of $\gdb$ has a
theoretical interest of its own: it shows that aggregating base predictors reduced to a
single response, hence individually inconsistent, can reach the minimax rate, as for the
bagged nearest neighbor rule in dimension $d\ge3$ \citep{biau2010rate}, of which $\gdb$
is an analog with adaptive cells. The comparison with $\gmean$ then quantifies the price of predicting with a
single response: the same rate, a bound whose constant is larger by $2\sigma$, and a number of trees
of order $r_n^{-2}\log(1/\delta)$.

\paragraph{Toward Breiman's forest.}
The procedure departs from Breiman's algorithm in that the responses used inside a leaf
do not come from the sample that grew the tree, which is precisely what makes
Proposition~\ref{prop:properties} available. Whether the in-bag version $\gbag$, which is
the algorithm in use, can be analyzed for splitting rules that look at the responses
remains, to our knowledge, open; for rules that only look at the $X$'s, it is an affine
function of independent residuals conditionally on the $X_i$, on the bootstrap
indices and on $\xi_1,\dots,\xi_K$, as noted after Proposition~\ref{prop:properties}. Besides $\gbag$, a natural
estimator built on the construction bootstrap alone is the re-weighted forest
\begin{equation}\label{eq:g3}
\grw(x)
= \frac{\sum_{k=1}^{K}P^{(k*)}_m\big(Y\ind_{\cell}(X)\big)}
       {\sum_{k=1}^{K}P^{(k*)}_m\big(\ind_{\cell}(X)\big)}
= \sum_{k=1}^{K}w_k(x)\,\hat T_k(x),
\qquad
w_k(x)\ \propto\ P^{(k*)}_m\big(\ind_{\cell}(X)\big),
\end{equation}
which weights each tree proportionally to the mass of its leaf, the weights $w_k(x)$
being nonnegative and summing to one. Expanding the bootstrap measures,
$\grw(x)=\sum_{i=1}^n\alpha_i(x)Y_i$ with
\[
\alpha_i(x)\ \propto\ \sum_{k=1}^{K}M^{(k)}_i\,\ind_{\cell}(X_i),
\]
where $M^{(k)}_i$ is the number of copies of $(X_i,Y_i)$ in the $k$-th construction
bootstrap sample: the weight of an observation is the number of trees whose cell
contains both $X_i$ and $x$, counted with in-bag multiplicities. Up to these
multiplicities, this is the kernel random forest of \citet{scornet2016random}; the
weights through which \citet{lin2006random}, \citet{meinshausen06} and
\citet{athey2019generalized} read forests as adaptive kernel rules are instead
normalized tree by tree, as in $\gbag$ and $\gmean$. The difference with
$\gbag$ of \eqref{eq:g0} is the weight given to a tree: uniform for $\gbag$,
proportional to the mass of its leaf for $\grw$. Obtaining rates for $\grw$
when the splits depend on the responses and the leaves are small is, in our view, the
most interesting question left open here, and the one that would come closest to
Breiman's algorithm. In another direction, if \ref{cond:E} is weakened to a moment
condition, the proofs of Propositions~\ref{prop:V} and~\ref{prop:W} no longer apply. A
median-of-means over groups of trees could handle the randomization term, but not the
local noise term $\hat W$, whose summands all involve the same residuals
$\varepsilon_1,\dots,\varepsilon_n$; and a plain median of the responses $\cY^{**}_k(x)$
would target a median of $K^{-1}\sum_k\hat P_k(\cdot\mid x)$ rather than its mean
$\gmean(x)$.

\paragraph{Other prediction measures.}
The second bootstrap has been drawn from $P_n$, but it could be drawn from any
probability measure on the observations that is fixed given $\cF$ and charges $\cell$,
for instance one that favors the observations close to $x$. This would leave
Proposition~\ref{prop:properties} unchanged, with $\hat P_k$ replaced by the
corresponding conditional measure, and might improve the constants. In the same
direction, the conditional measures \eqref{eq:condmeas} may be of interest for data
compression, each tree being summarized by a partition together with one measure per
cell; connections with prototype rules are worth exploring.

\paragraph{Smoother regression functions.}
Under \ref{cond:L} the bias is controlled by the diameter of the cells only. If $g$ is
smoother, one should rather decompose, for each $k$,
\begin{align*}
\frac{P_n\big(g(X)\ind_{\cell}(X)\big)}{P_n(\cell)}-g(x)
&= \left(\frac{P_n\big(g(X)\ind_{\cell}(X)\big)}{P_n(\cell)}
-\frac{P\big(g(X)\ind_{\cell}(X)\big)}{P(\cell)}\right)\\
&\quad+\left(\frac{P\big(g(X)\ind_{\cell}(X)\big)}{P(\cell)}-g(x)\right),
\end{align*}
the second term being of smaller order when $x$ is close to the conditional barycenter of
its cell. We leave this refinement for future work, as well as an integrated version of
Theorem~\ref{thm:main} without logarithmic factor: the uniform control of
Theorem~\ref{thm:supnorm} only yields the integrated rate up to the factor
$(\log n)^{2/(d+2)}$.

\paragraph{Sample splitting.}
The simplest way to make the responses averaged in a leaf independent of the leaf is to
split the data once and for all into two halves of size $n/2$, to grow every tree on
$m\le n/2$ draws from the first half, and to average, in the leaf containing $x$, the
responses of the second half. Conditionally on the first half and on the construction
randomness, the cell is then fixed and the second half is an independent sample, so that
no uniformity over $\cA$ is needed. For leaves satisfying \ref{cond:R},
\ref{cond:large} and \ref{cond:S}, Lemma~\ref{lem:boot_lower}, inequality
\eqref{eq:vapnik4} and the arguments of the proof of Proposition~\ref{prop:B}, applied to
the first half, give
$\Lamz/m\lesssim P(\cell)\lesssim c_n\Lamz/m$, and the error is at most, up to
constants,
\[
\sqrt{\frac{\sigma^2\log(1/\delta)\,m}{n\,\Lamz}}
+L\beta\left(\frac{c_n\Lamz}{mb}\right)^{1/d},
\]
that is, the bound $\Delta'_n$ of Theorem~\ref{thm:main} deprived of its in-bag term; it leads
to the same choice of $m$ and to the same rate $r_n$. The lower bound of
\ref{cond:large} is needed here as well, since a leaf built from the data and carrying a
bounded number of construction points may have an arbitrarily small mass. With leaves
carrying of order $\Lamz$ construction points, the regime $m/n\to0$ of
Corollary~\ref{cor:rate} is thus dictated by the balance between bias and noise. The
double bootstrap only adds the requirement $m\Lamz/n\to0$, which makes its in-bag term
negligible and holds in this regime; with $m$ of order $n$ and larger leaves, this term
would no longer be negligible, whereas sample splitting has no such term. The global
split, however, gives up half of the data for each of the two tasks, and the honest
trees of \citet{wager2018estimation}, which split tree by tree, still predict from one
half of their subsample; in the regime of Corollary~\ref{cor:rate}, the double bootstrap
avoids both losses at no cost in rate.

\newpage
\appendix

%==============================================================================
\section{Auxiliary results and technical lemmas}\label{app:aux}
%==============================================================================

This appendix gathers the auxiliary results used in the proofs of
Appendix~\ref{app:proofs}. We begin with the first-hit
property on which Proposition~\ref{prop:properties} rests, and then record the
concentration inequalities that the three error terms of \eqref{eq:decomp} require.

\begin{lemma}[First-hit property]\label{lem:firsthit}
Let $Z_1,Z_2,\dots$ be independent and identically distributed random elements of a
measurable space $(\mathcal Z,\mathcal B)$, with common law $Q$, and let
$V\in\mathcal B$ be such that $p:=Q(V)>0$. Let
\[
N=\min\{i\ge1\ :\ Z_i\in V\},
\]
with the convention $\min\emptyset=+\infty$. Then $N$ is almost surely finite and
geometrically distributed with parameter $p$, the random element $Z_N$ has law
$Q(\cdot\mid V)$, and $N$ and $Z_N$ are independent.
\end{lemma}

\begin{proof}
Fix $i\ge1$ and $B\in\mathcal B$. The event $\{N=i,\,Z_N\in B\}$ is the intersection of
$\{Z_1\notin V\},\dots,\{Z_{i-1}\notin V\}$ and $\{Z_i\in V\cap B\}$, which concern
distinct and independent variables, so that
\begin{equation}\label{eq:firsthit}
\PP\big(N=i,\ Z_N\in B\big)
= \Big(\prod_{j=1}^{i-1}\PP(Z_j\notin V)\Big)\,\PP(Z_i\in V\cap B)
= (1-p)^{i-1}\,Q(V\cap B).
\end{equation}
Taking $B=\mathcal Z$ in \eqref{eq:firsthit} gives $\PP(N=i)=(1-p)^{i-1}p$, so that $N$
is geometric with parameter $p$ and, $p$ being positive,
$\PP(N<\infty)=p\sum_{i\ge0}(1-p)^{i}=1$; in particular $Z_N$ is well defined almost
surely, and it is a random element of $\mathcal Z$ since
$\{N=i,\,Z_N\in B\}=\{N=i\}\cap\{Z_i\in B\}$ is measurable for every $i$. Summing
\eqref{eq:firsthit} over $i\ge1$ and using $\sum_{i\ge1}(1-p)^{i-1}=1/p$,
\[
\PP(Z_N\in B)=\frac{Q(V\cap B)}{p}=Q(B\mid V),
\]
which is the announced law. Finally, \eqref{eq:firsthit} factorizes as
$\PP(N=i)\,\PP(Z_N\in B)$ for all $i$ and $B$, which is the independence of $N$ and
$Z_N$.
\end{proof}

We now record the classical relative deviation inequalities of \citet{vapnik1971uniform}, in the form given by \citet{anthony1993result}; see also \citet[Theorem~5.1]{boucheron2005theory}.

\begin{lemma}\label{lem:vapnik}
Let $Z,Z_1,\dots,Z_n$ be independent and identically distributed with law $Q$ on a
measurable space, let $Q_n$ be the associated empirical measure and let $\cA$ be a class
of measurable sets. For every $\delta\in(0,1)$, each of the following two events has
probability at least $1-\delta$:
\begin{align}
\forall A\in\cA\text{ with }Q(A)>0:\quad
Q_n(A)&\ \ge\ Q(A)\left(1-\sqrt{\frac{4\log\big(4\cS_{\cA}(2n)/\delta\big)}{nQ(A)}}\right),
\label{eq:vapnik1}\\
\forall A\in\cA\text{ with }Q_n(A)>0:\quad
Q(A)&\ \ge\ Q_n(A)\left(1-\sqrt{\frac{4\log\big(4\cS_{\cA}(2n)/\delta\big)}{nQ_n(A)}}\right).
\label{eq:vapnik2}
\end{align}
In particular, \eqref{eq:vapnik1} and \eqref{eq:vapnik2} respectively imply that each
of the following two events has probability at least $1-\delta$:
\begin{align}
\forall A\in\cA:\quad
Q(A)&\ \le\ 2Q_n(A)+\frac{4}{n}\log\left(\frac{4\cS_{\cA}(2n)}{\delta}\right),
\label{eq:vapnik3}\\
\forall A\in\cA:\quad
Q_n(A)&\ \le\ 2Q(A)+\frac{4}{n}\log\left(\frac{4\cS_{\cA}(2n)}{\delta}\right).
\label{eq:vapnik4}
\end{align}
\end{lemma}

\begin{proof}[Proof of \eqref{eq:vapnik3} and \eqref{eq:vapnik4}]
Write $\kappa=\log(4\cS_{\cA}(2n)/\delta)$ and recall that $\sqrt{uv}\le u/2+v/2$ for
$u,v\ge0$. On the event of \eqref{eq:vapnik1}, for every $A\in\cA$ with $Q(A)>0$, one has
$Q(A)\le Q_n(A)+\sqrt{4\kappa Q(A)/n}\le Q_n(A)+Q(A)/2+2\kappa/n$, whence
\eqref{eq:vapnik3}, which is trivial when $Q(A)=0$. Likewise, on the event of
\eqref{eq:vapnik2}, for every $A\in\cA$ with $Q_n(A)>0$, one has
$Q_n(A)\le Q(A)+\sqrt{4\kappa Q_n(A)/n}\le Q(A)+Q_n(A)/2+2\kappa/n$, whence
\eqref{eq:vapnik4}, which is trivial when $Q_n(A)=0$.
\end{proof}

When a tree is built on a bootstrap sample, conditions \ref{cond:large} and
\ref{cond:S} bear on its construction sample, whereas the proofs need the empirical mass
$P_n$ of its leaves. Applying \eqref{eq:vapnik2} conditionally on the data, with $P_n$ in
the role of the underlying distribution and $P^{(k*)}_m$ in the role of the empirical
measure, transfers the former into the latter.

\begin{lemma}\label{lem:boot_lower}
Let $\cA$ be a class of subsets of $\RR^d$ of VC dimension $v$, let $n\ge m\ge1$,
$\delta\in(0,1)$, $\gamma>8$, and set $\Lambda_v:=\log\big(4(2n+1)^v/\delta\big)$; for the
class of rectangles, $v=2d$ and $\Lambda_{2d}=\Lamz$. Let
$K\ge1$ satisfy $\log K\le\Lambda_v$, and let $P^{(1*)}_m,\dots,P^{(K*)}_m$ be the
empirical measures of $K$ samples of size $m$, each drawn with replacement from $\cD_n$.
Let $A_1,\dots,A_K\in\cA$ be random sets, possibly depending on $\cD_n$, on these samples
and on any additional randomization, such as $\xi_1,\dots,\xi_K$, and let
$\mathcal L$ be the event that $mP^{(k*)}_m(A_k)\ge\gamma\Lambda_v$ for every $k\le K$.
Then there is an event $E$, which does not depend on $A_1,\dots,A_K$ and has conditional
probability at least $1-\delta$ given $\cD_n$, such that, on $\mathcal L\cap E$, for every
$k\le K$,
\[
nP_n(A_k)\ \ge\ \frac nm\Big(1-\sqrt{8/\gamma}\Big)\,mP^{(k*)}_m(A_k)
\ \ge\ \frac nm\,\big(\gamma-2\sqrt{2\gamma}\big)\,\Lambda_v .
\]
In particular, $E$ has probability at least $1-\delta$ conditionally on $(X_i)_{i\le n}$,
and unconditionally.
\end{lemma}

\begin{proof}
Fix $k\le K$. Conditionally on $\cD_n$, the $k$-th sample is
made of $m$ independent draws with law $P_n$, and $P^{(k*)}_m$ is its empirical measure.
Inequality \eqref{eq:vapnik2}, applied conditionally on $\cD_n$ with $Q=P_n$,
$Q_n=P^{(k*)}_m$, the sample size $m$ in place of $n$ and the level $\delta/K$ in place of
$\delta$, therefore provides an event $E_k$, defined from $\cD_n$ and the $k$-th sample
only, such that $\PP(E_k^c\mid\cD_n)\le\delta/K$ and, on $E_k$, for all $A\in\cA$ with
$P^{(k*)}_m(A)>0$,
\begin{equation}\label{eq:bootlow1}
P_n(A)\ \ge\ P^{(k*)}_m(A)\left(1-\sqrt{\frac{4\log\big(4K\cS_{\cA}(2m)/\delta\big)}
{mP^{(k*)}_m(A)}}\right).
\end{equation}

Since $\cA$ has VC dimension $v$ and $m\le n$,
$\cS_{\cA}(2m)\le(2m+1)^v\le(2n+1)^v$, so that, using $\log K\le\Lambda_v$,
\[
\log\left(\frac{4K\cS_{\cA}(2m)}{\delta}\right)
\ \le\ \log K+\log\left(\frac{4(2n+1)^v}{\delta}\right)
\ =\ \log K+\Lambda_v\ \le\ 2\Lambda_v .
\]
Hence, for every $A\in\cA$ with $mP^{(k*)}_m(A)\ge\gamma\Lambda_v$,
\[
\frac{4\log\big(4K\cS_{\cA}(2m)/\delta\big)}{mP^{(k*)}_m(A)}
\ \le\ \frac{8\Lambda_v}{\gamma\Lambda_v}\ =\ \frac8\gamma ,
\]
and \eqref{eq:bootlow1} gives, on $E_k$, $P_n(A)\ge(1-\sqrt{8/\gamma})P^{(k*)}_m(A)$, the
factor $1-\sqrt{8/\gamma}$ being positive since $\gamma>8$. Multiplying by $n$, on $E_k$,
for every such $A$,
\begin{equation}\label{eq:bootlow2}
nP_n(A)\ \ge\ n\Big(1-\sqrt{8/\gamma}\Big)P^{(k*)}_m(A)
\ =\ \frac nm\Big(1-\sqrt{8/\gamma}\Big)\,mP^{(k*)}_m(A).
\end{equation}

Let now $E=\bigcap_{k\le K}E_k$. It is defined from $\cD_n$
and the $K$ samples only, hence does not depend on $A_1,\dots,A_K$, and, by a union bound,
\[
\PP\big(E^c\mid\cD_n\big)\ \le\ \sum_{k=1}^K\PP\big(E_k^c\mid\cD_n\big)
\ \le\ K\cdot\frac\delta K\ =\ \delta .
\]

Fix finally an outcome in $\mathcal L\cap E$ and $k\le K$. The set
$A_k$ belongs to $\cA$ and satisfies $mP^{(k*)}_m(A_k)\ge\gamma\Lambda_v>0$, by definition
of $\mathcal L$. Since \eqref{eq:bootlow2} holds on $E_k$ simultaneously for all
$A\in\cA$ with $mP^{(k*)}_m(A)\ge\gamma\Lambda_v$, it holds in particular for $A=A_k$,
whatever the way $A_k$ has been chosen: this is the first inequality of the statement.
Using once more $mP^{(k*)}_m(A_k)\ge\gamma\Lambda_v$, together with
$\gamma(1-\sqrt{8/\gamma})=\gamma-\sqrt{8\gamma}=\gamma-2\sqrt{2\gamma}$,
\[
\frac nm\Big(1-\sqrt{8/\gamma}\Big)\,mP^{(k*)}_m(A_k)
\ \ge\ \frac nm\Big(1-\sqrt{8/\gamma}\Big)\gamma\Lambda_v
\ =\ \frac nm\,\big(\gamma-2\sqrt{2\gamma}\big)\,\Lambda_v ,
\]
which is the second inequality.

Finally, since $\sigma(X_1,\dots,X_n)\subset\sigma(\cD_n)$,
the tower property gives
$\PP(E^c\mid X_{1:n})=\EE\big[\PP(E^c\mid\cD_n)\,\big|\,X_{1:n}\big]\le\delta$, and taking
expectations, $\PP(E^c)\le\delta$.
\end{proof}

The randomization term is handled with Bernstein's inequality, in the following two-sided
form. It follows from \citet[Theorem~2.10]{boucheron2013concentration}, applied to the
centered variables $Z_k-\EE Z_k$, whose variances sum to $K\varsigma^2$, and to their
opposites, together with a union bound.

\begin{lemma}\label{lem:bernstein}
Let $Z_1,\dots,Z_K$ be independent real random variables with $|Z_k-\EE Z_k|\le M$
almost surely, and let $\varsigma^2=K^{-1}\sum_{k=1}^K\Var(Z_k)$. Then, for all $t>0$,
\[
\PP\left(\left|K^{-1}\sum_{k=1}^{K}(Z_k-\EE Z_k)\right|
\ \ge\ \sqrt{\frac{2\varsigma^2t}{K}}+\frac{Mt}{3K}\right)\ \le\ 2e^{-t}.
\]
\end{lemma}

Applying it requires a bound on the conditional variance of the base predictors, that is,
on the empirical second moment of the residuals inside a cell, uniformly over the cells.
Since the residuals are only sub-Gaussian, their squares are sub-exponential, and we
shall use the following standard facts.

\begin{definition}
A random variable $Z$ is sub-exponential with parameters $(\nu,\alpha)$ if
$\EE\big[e^{s(Z-\EE Z)}\big]\le e^{s^2\nu^2/2}$ for all $|s|<1/\alpha$.
\end{definition}

\begin{proposition}\label{prop:subexp}
The following hold.
\begin{enumerate}[label=(\roman*),leftmargin=*]
\item\label{it:first} If $Z$ is sub-Gaussian with parameter $\sigma^2$, then $Z^2$ is
      sub-exponential with parameters $(8\sigma^2,4\sigma^2)$.
\item\label{it:second} If $Z$ is sub-exponential with parameters $(\nu,\alpha)$ then, for
      every $a\ge0$, $aZ$ is sub-exponential with parameters $(a\nu,a\alpha)$.
\item\label{it:third} If moreover $a\in(0,1]$, then $aZ$ is sub-exponential with
      parameters $(a\nu,\alpha)$.
\item\label{it:fourth} If $Z_1,Z_2$ are independent and sub-exponential with parameters
      $(\nu_1,\alpha)$ and $(\nu_2,\alpha)$, then $Z_1+Z_2$ is sub-exponential with
      parameters $\big(\sqrt{\nu_1^2+\nu_2^2},\alpha\big)$.
\item\label{it:fifth} If $Z$ is sub-exponential with parameters $(\nu,\alpha)$, then for
      all $t\ge0$,
      \[
      \PP(Z-\EE Z>t)\ \le\
      \exp\left(\frac{-t^2}{2\nu^2}\right)\ind_{\{0\le t\le\nu^2/\alpha\}}
      +\exp\left(\frac{-t}{2\alpha}\right)\ind_{\{t>\nu^2/\alpha\}} .
      \]
\end{enumerate}
\end{proposition}

\begin{proof}
Item \ref{it:second} follows by scaling, \ref{it:third} from the fact that the bound is
then required on the smaller domain $|s|<1/\alpha$, and \ref{it:fourth} from the
factorization of the moment generating function.

\smallskip\noindent\emph{Proof of \ref{it:first}.} Sub-Gaussianity gives
$\PP(|Z|>t)\le2e^{-t^2/(2\sigma^2)}$ for all $t\ge0$. Hence, for $k\ge1$,
\[
\EE(Z^{2k})=\int_0^{\infty}\PP(Z^{2k}>t)\,dt
=2k\int_0^{\infty}t^{2k-1}\PP(|Z|>t)\,dt
\le4k\int_0^{\infty}t^{2k-1}e^{-t^2/(2\sigma^2)}\,dt,
\]
and the change of variable $u=t^2/(2\sigma^2)$ yields
\[
\EE(Z^{2k})\ \le\ 4k\int_0^{\infty}(2\sigma^2u)^{k}e^{-u}\frac{du}{2u}
=4k\,2^{k-1}\sigma^{2k}\Gamma(k)=2\,k!\,(2\sigma^2)^{k}.
\]
Let $W=Z^2-\EE(Z^2)$. From $-\EE(Z^2)\le W\le Z^2$ we get $|W|\le\max(Z^2,\EE(Z^2))$, so
that, using Jensen's inequality in the last step,
\[
\EE(|W|^k)\ \le\ \EE\big(Z^{2k}\big)+\EE\big(Z^{2}\big)^k\ \le\ 2\,\EE\big(Z^{2k}\big)
\ \le\ 4\,k!\,(2\sigma^2)^k .
\]
Therefore $|s|^k\EE(|W|^k)/k!\le4(2|s|\sigma^2)^k$ for every real $s$, the series
$\sum_{k\ge2}s^k\EE(W^k)/k!$ converges absolutely for $|s|<1/(2\sigma^2)$, and since
$\EE(W)=0$,
\[
\EE\big(e^{sW}\big)\ \le\ 1+4\sum_{k\ge2}(2|s|\sigma^2)^k
=1+4\,\frac{(2|s|\sigma^2)^2}{1-2|s|\sigma^2}.
\]
For $2|s|\sigma^2\le1/2$, that is $|s|\le1/(4\sigma^2)$, the last fraction is at most
$2(2|s|\sigma^2)^2$, so that, using $1+u\le e^u$,
\[
\EE\big(e^{sW}\big)\ \le\ 1+8(2|s|\sigma^2)^2\ \le\
\exp\big(32\sigma^4s^2\big)=\exp\big((8\sigma^2)^2s^2/2\big).
\]

\smallskip\noindent\emph{Proof of \ref{it:fifth}.} By the Cramér--Chernoff method, for
$s\in[0,1/\alpha)$, $\PP(Z-\EE Z>t)\le\exp(-st+s^2\nu^2/2)$, hence
$\PP(Z-\EE Z>t)\le\inf_{s\in[0,1/\alpha)}\exp(-st+s^2\nu^2/2)$. The unconstrained
minimizer is $s=t/\nu^2$; if $t\le\nu^2/\alpha$ it belongs to the closure of the
interval and, by continuity, the infimum equals $\exp(-t^2/(2\nu^2))$. Otherwise the
map is decreasing on $[0,1/\alpha)$
and the infimum equals $\exp(-t/\alpha+\nu^2/(2\alpha^2))\le\exp(-t/(2\alpha))$, where we
used $\nu^2/\alpha\le t$.
\end{proof}

Combining Proposition~\ref{prop:subexp} with a union bound over the traces of $\cA$ on
the sample gives the two uniform controls we need: one for the squares of the residuals,
which enter the conditional variance, and one for sums of residuals over a subsample,
which enter the in-bag part of the local noise term. In the first statement the supremum
is restricted to the sets containing at least one observation.

\begin{lemma}\label{lem:sqres}
Let $n\ge1$ and $\delta\in(0,1/8)$. Assume \ref{cond:E} and let $\cA$ be a deterministic
class of subsets of $\RR^d$. Then, conditionally on $(X_1,\dots,X_n)$, with probability
at least $1-\delta$,
\[
\sup_{A\in\cA\,:\,nP_n(A)\ge1}
\frac{\sum_{i=1}^n\big(\varepsilon_i^2-\EE(\varepsilon_i^2\mid X_i)\big)\ind_{A}(X_i)}
{\sqrt{\sum_{j=1}^n\ind_{A}(X_j)}}
\ \le\ 8\sigma^2\log\left(\frac{\cS_{\cA}(n)}{\delta}\right).
\]
\end{lemma}

\begin{proof}
Write $\PP_{X_{1:n}}$ for the conditional probability given $X_1,\dots,X_n$ and let
\[
\Theta=\Big\{(\ind_A(X_1),\dots,\ind_A(X_n))\,:\,A\in\cA\Big\}\setminus\{(0,\dots,0)\},
\qquad \#\Theta\le\cS_{\cA}(n).
\]
The supremum in the statement is bounded by the maximum over
$\theta=(\theta_1,\dots,\theta_n)\in\Theta$ of
$S(\theta):=\sum_{i=1}^n\varepsilon_i^2\theta_i/\sqrt{\sum_j\theta_j}$ minus its
conditional mean, so that, for every $t>0$,
\[
\PP_{X_{1:n}}\big(\textstyle\sup(\cdot)>t\big)
\ \le\ \sum_{\theta\in\Theta}
\PP_{X_{1:n}}\big(S(\theta)-\EE[S(\theta)\mid X_{1:n}]>t\big).
\]
Fix $\theta\in\Theta$. Conditionally on $X_1,\dots,X_n$, the pairs $(X_i,Y_i)$ being
independent, the residuals $\varepsilon_1,\dots,\varepsilon_n$ are independent, and
$\varepsilon_i$ has the conditional law of $\varepsilon$ given $X=X_i$. By \ref{cond:E}
and Proposition~\ref{prop:subexp}\ref{it:first}, each $\varepsilon_i^2$ is thus,
conditionally on $X_1,\dots,X_n$, sub-exponential with parameters
$(8\sigma^2,4\sigma^2)$. Since $a_i:=\theta_i/\sqrt{\sum_j\theta_j}\in[0,1]$,
Proposition~\ref{prop:subexp}\ref{it:third} shows that $a_i\varepsilon_i^2$ is
sub-exponential with parameters $(8\sigma^2a_i,4\sigma^2)$, trivially so when $a_i=0$,
and Proposition~\ref{prop:subexp}\ref{it:fourth}, applied repeatedly to these $n$
conditionally independent variables, together with $\theta_i^2=\theta_i$, gives that
$S(\theta)$ is sub-exponential with parameters $(\nu,\alpha)=(8\sigma^2,4\sigma^2)$,
because $\nu=8\sigma^2\sqrt{\sum_i\theta_i^2/\sum_j\theta_j}=8\sigma^2$. Since
$\nu^2/\alpha=16\sigma^2$ and $2\alpha=8\sigma^2$,
Proposition~\ref{prop:subexp}\ref{it:fifth} yields
\[
\PP_{X_{1:n}}\big(S(\theta)-\EE[S(\theta)\mid X_{1:n}]>t\big)
\ \le\ e^{-t^2/(128\sigma^4)}\ind_{\{t\le16\sigma^2\}}
+e^{-t/(8\sigma^2)}\ind_{\{t>16\sigma^2\}} .
\]
Take $t=8\sigma^2\log(\cS_{\cA}(n)/\delta)$. Since $\delta<1/8<e^{-2}$ and
$\cS_{\cA}(n)\ge1$, we have $\log(\cS_{\cA}(n)/\delta)>2$, hence $t>16\sigma^2$ and the
above bound is $\delta/\cS_{\cA}(n)$ for each $\theta$. Summing over $\Theta$ concludes.
\end{proof}

\begin{lemma}\label{lem:localnoise}
Let $\delta\in(0,1)$. Assume \ref{cond:E}, let $\cA$ be a deterministic class of subsets
of $\RR^d$, and let $J\subset\{1,\dots,n\}$ be a random set of indices, independent of
$\cD_n$. Write
$N_J(A)=\#\{i\in J:X_i\in A\}$. With probability at least $1-\delta$, for all
$A\in\cA$,
\[
\Big|\sum_{i\in J}\varepsilon_i\ind_A(X_i)\Big|
\ \le\ \sqrt{2\sigma^2N_J(A)\log\big(2\,\cS_{\cA}(n)/\delta\big)} .
\]
In particular, for $J=\{1,\dots,n\}$, for all $A\in\cA$ with $P_n(A)>0$,
\[
\left|\frac{P_n\big(\varepsilon\ind_A(X)\big)}{P_n\big(\ind_A(X)\big)}\right|
\ \le\ \sqrt{\frac{2\sigma^2\log\big(2\,\cS_{\cA}(n)/\delta\big)}{n\,P_n(A)}} .
\]
\end{lemma}

\begin{proof}
This is a two-sided version of Theorem~2 of \cite{bettinger2026pointwise}, stated for a
subsample; we recall the argument. Work conditionally on $X_1,\dots,X_n$ and on $J$:
since $J$ is independent of $\cD_n$, the residuals $\varepsilon_i$, $i\in J$, are then
independent and sub-Gaussian with parameter $\sigma^2$ by \ref{cond:E}. Let $\Theta_J$
be the set of nonzero vectors $(\ind_A(X_i))_{i\in J}$, $A\in\cA$, so that
$\#\Theta_J\le\cS_{\cA}(n)$, and write, for $\theta\in\Theta_J$,
$R(\theta)=\sum_{i\in J}\varepsilon_i\theta_i/\sqrt{\sum_{j\in J}\theta_j}$. Then
$R(\theta)$ is sub-Gaussian with parameter
$\sigma^2\sum_i\theta_i^2/\sum_j\theta_j=\sigma^2$, using $\theta_i^2=\theta_i$, so that
its conditional probability of exceeding $t$ in absolute value is at most
$2e^{-t^2/(2\sigma^2)}$ and, by a union bound over $\Theta_J$,
\[
\PP\left(\max_{\theta\in\Theta_J}|R(\theta)|>t\ \Big|\ X_{1:n},J\right)
\ \le\ 2\,\cS_{\cA}(n)\,e^{-t^2/(2\sigma^2)} ,
\]
which equals $\delta$ for $t=\sqrt{2\sigma^2\log(2\cS_{\cA}(n)/\delta)}$. On the
complementary event, for every $A\in\cA$ with $N_J(A)\ge1$, whose trace on
$(X_i)_{i\in J}$ is some $\theta\in\Theta_J$,
$|\sum_{i\in J}\varepsilon_i\ind_A(X_i)|=\sqrt{N_J(A)}\,|R(\theta)|\le\sqrt{N_J(A)}\,t$,
and the bound is trivial when $N_J(A)=0$. The second statement follows by dividing by
$nP_n(A)=N_{\{1,\dots,n\}}(A)$, and the level $\delta$ being deterministic, one may
integrate with respect to $(X_1,\dots,X_n)$ and $J$.
\end{proof}

%==============================================================================
\section{Proofs of the main results}\label{app:proofs}
%==============================================================================

Throughout this section, $\cA$ is the class of axis-aligned rectangles of $\RR^d$, so
that $v=2d$ and $\cS_{\cA}(n)\le(n+1)^{2d}$, and all the cells $\cell$ belong to $\cA$.
Recall that $\log K\le\Lamz$ and that $\Omega_0$ belongs to $\cF$. The goal is to prove
Theorem~\ref{thm:main}, and then Corollary~\ref{cor:rate}, which are the main results of
the paper (Section~\ref{sec:results}). We first prove
Proposition~\ref{prop:properties}, which describes the law of the prediction of a tree.
We then prove Propositions~\ref{prop:V}, \ref{prop:W} and \ref{prop:B}, which bound the
three terms of the decomposition \eqref{eq:decomp}, in the order in which they are
stated. Combining them gives Theorem~\ref{thm:main}, from which
Corollary~\ref{cor:rate} follows by the choice of $m$ and $K$. Theorem~\ref{thm:supnorm}
and Corollary~\ref{cor:supnorm}, on estimation in sup norm, are proved last, along the
same lines, using the auxiliary results of Appendix~\ref{app:aux}.

\subsection*{Proof of Proposition~\ref{prop:properties}}
We work conditionally on $\cF$, so that the cells $\cV^{(1*)}_m(x),\dots,\cV^{(K*)}_m(x)$
are fixed sets, and we fix $k\in\{1,\dots,K\}$.

(i) Conditionally on $\cD_n$, the construction indices $I^{(k)}_j$, the $K$ prediction
samples and $\xi_1,\dots,\xi_K$ are mutually independent, by the construction of
Section~\ref{sec:framework}. Conditioning in addition on the construction indices and
on $\xi_1,\dots,\xi_K$ therefore leaves the joint law of the prediction
samples unchanged: conditionally on $\cF$, the $K$ prediction samples are independent of
one another, and each of them is a sequence of independent draws from $P_n$. The pair
$(\cX^{**}_k(x),\cY^{**}_k(x))$ is a measurable function of the $k$-th one alone, the
cell being $\cF$-measurable; independence across $k$ follows, and $\cE^{**}_k(x)$ is a
function of this pair.

(ii) By (i), conditionally on $\cF$, the points $Z_i:=(X^{(k**)}_i,Y^{(k**)}_i)$,
$i\ge1$, are independent with common law $P_n$. Let
$V=\cell\times\RR$, so that $P_n(V)=P_n(\cell)>0$ by assumption and
$N_k(x)=\min\{i\ge1:Z_i\in V\}$. Lemma~\ref{lem:firsthit}, stated in Appendix~\ref{app:aux}, applies and yields
\[
\big(\cX^{**}_k(x),\cY^{**}_k(x)\big)=Z_{N_k(x)}\ \sim\ P_n(\cdot\mid V)
=\frac{\sum_{i=1}^n\delta_{(X_i,Y_i)}\,\ind_{\cell}(X_i)}
{\sum_{i=1}^n\ind_{\cell}(X_i)} .
\]
The second marginal of this law is $\hat P_k(\cdot\mid x)$ of \eqref{eq:condmeas},
whence $\cY^{**}_k(x)\sim\hat P_k(\cdot\mid x)$. Moreover $\varepsilon_i=Y_i-g(X_i)$ is
a measurable function of $(X_i,Y_i)$, so the image of $P_n(\cdot\mid V)$ by
$(u,y)\mapsto y-g(u)$ is
\[
\frac{\sum_{i=1}^n\delta_{\varepsilon_i}\,\ind_{\cell}(X_i)}
{\sum_{i=1}^n\ind_{\cell}(X_i)}=\hat P^{\varepsilon}_k(\cdot\mid x),
\]
and $\cE^{**}_k(x)=\cY^{**}_k(x)-g(\cX^{**}_k(x))$ has law $\hat P^{\varepsilon}_k(\cdot\mid x)$.

(iii) By the definition of $N_k(x)$ one has $\cX^{**}_k(x)=X^{(k**)}_{N_k(x)}\in\cell$,
and $\cY^{**}_k(x)=g(\cX^{**}_k(x))+\cE^{**}_k(x)$ holds by the definition of
$\cE^{**}_k(x)$.
\qed

\subsection*{Proof of Proposition~\ref{prop:V}}
\emph{Step 1: Bernstein's inequality conditionally on $\cF$.}
We work on $\Omega_0$, which belongs to $\cF$.
By Proposition~\ref{prop:properties}, conditionally on $\cF$ the variables
$\cE^{**}_1(x),\dots,\cE^{**}_K(x)$ are independent, $\cE^{**}_k(x)$ has law
$\hat P^{\varepsilon}_k(\cdot\mid x)$ and therefore
$\EE[\cE^{**}_k(x)\mid\cF]=\int\varepsilon\,\hat P^{\varepsilon}_k(d\varepsilon\mid x)$ and
\[
\big|\cE^{**}_k(x)-\EE[\cE^{**}_k(x)\mid\cF]\big|\ \le\ 2\max_{i=1,\dots,n}|\varepsilon_i|
\qquad\text{almost surely,}
\]
since $\hat P^{\varepsilon}_k(\cdot\mid x)$ is supported by $\{\varepsilon_1,\dots,\varepsilon_n\}$.
Applying Lemma~\ref{lem:bernstein} with $M=2\max_i|\varepsilon_i|$, and using
$M/3\le\max_i|\varepsilon_i|$, we obtain that for every $\tau>0$, with conditional
probability at least $1-2e^{-\tau}$,
\begin{equation}\label{eq:bern}
|\hat V|\ \le\ \sqrt{\frac{2\hat\sigma_K^2\,\tau}{K}}
+\frac{\tau}{K}\max_{i=1,\dots,n}|\varepsilon_i|,
\qquad
\hat\sigma^2_K:=K^{-1}\sum_{k=1}^{K}\Var\big(\cE^{**}_k(x)\mid\cF\big).
\end{equation}

\emph{Step 2: bounding the conditional variance.}
Write
\begin{equation}\label{eq:psin}
\hat\Psi_n:=\left(\ \sup_{A\in\cA\,:\,nP_n(A)\ge1}
\frac{\sum_{i=1}^n\big(\varepsilon_i^2-\EE(\varepsilon_i^2\mid X_i)\big)\ind_A(X_i)}
{\sqrt{\sum_{i=1}^n\ind_A(X_i)}}\ \right)_{\!+},
\end{equation}
a nonnegative quantity, measurable with respect to $\cF$: the ratio inside the supremum
only depends on the trace $(\ind_A(X_1),\dots,\ind_A(X_n))$ of $A$ on the sample, which
takes at most $\cS_{\cA}(n)$ values, so that the supremum is a maximum of finitely many
measurable variables. Since the variance is bounded
by the second moment,
\[
\Var\big(\cE^{**}_k(x)\mid\cF\big)\ \le\ \EE\big[(\cE^{**}_k(x))^2\mid\cF\big]
=\frac{\sum_{i=1}^n\varepsilon_i^2\ind_{\cell}(X_i)}{\sum_{i=1}^n\ind_{\cell}(X_i)} .
\]
Writing
$\varepsilon_i^2=(\varepsilon_i^2-\EE(\varepsilon_i^2\mid X_i))+\EE(\varepsilon_i^2\mid X_i)$
and using $\EE(\varepsilon_i^2\mid X_i)\le\sigma^2$ from \ref{cond:E},
\[
\frac{\sum_{i=1}^n\varepsilon_i^2\ind_{\cell}(X_i)}{\sum_{i=1}^n\ind_{\cell}(X_i)}
\ \le\ \frac{\hat\Psi_n}{\sqrt{nP_n(\cell)}}\ +\ \sigma^2 ,
\]
since $nP_n(\cell)\ge1$ and $\sqrt{nP_n(\cell)}\sqrt{\sum_i\ind_{\cell}(X_i)}=nP_n(\cell)$.
Taking the average over $k$ and bounding $nP_n(\cell)$ from below by its minimum over
$k$, which the positive part in \eqref{eq:psin} makes legitimate,
\begin{equation}\label{eq:varbound}
\hat\sigma^2_K\ \le\ \frac{\hat\Psi_n}{\sqrt{\min_{k\le K}nP_n(\cell)}}+\sigma^2 .
\end{equation}
The right-hand side of \eqref{eq:varbound} is measurable with respect to $\cF$, so that
\eqref{eq:bern} and \eqref{eq:varbound} may be combined; integrating \eqref{eq:bern} with
respect to the randomness of $\cF$ other than $X_1,\dots,X_n$, namely the responses, the
construction indices and $\xi_1,\dots,\xi_K$, the resulting inequality holds, conditionally on $(X_i)_{i\le n}$, with probability at least
$1-2e^{-\tau}$, on $\Omega_0$.

\emph{Step 3: the three auxiliary bounds.}
First, apply Lemma~\ref{lem:boot_lower} to the rectangles, so that $v=2d$ and
$\Lambda_v=\Lamz$, and to $A_k=\cell$: by \ref{cond:large}, $\Omega_0\subset\mathcal L$,
so that, with probability at least $1-\delta$, on $\Omega_0$,
\begin{equation}\label{eq:minPn}
\min_{k\le K}nP_n(\cell)\ \ge\ \frac{n}{m}\,\kappa_\gamma\,\Lamz .
\end{equation}
Recall that $P_n(\cell)>0$ on $\Omega_0$, so that Proposition~\ref{prop:properties}
applies there. Second, by
Lemma~\ref{lem:sqres}, with conditional probability at least $1-\delta$,
$\hat\Psi_n\le8\sigma^2\log(\cS_{\cA}(n)/\delta)$, the bound being nonnegative. Third, by \ref{cond:E} and a union bound, for
every $t>0$, $\PP(\max_{i\le n}|\varepsilon_i|>t\mid X_{1:n})\le2ne^{-t^2/(2\sigma^2)}$,
so that with conditional probability at least $1-2\delta$,
\begin{equation}\label{eq:maxeps}
\max_{i=1,\dots,n}|\varepsilon_i|\ \le\ \sqrt{2\sigma^2\log(n/\delta)} .
\end{equation}

\emph{Step 4: conclusion.}
Combining \eqref{eq:bern}, \eqref{eq:varbound}, \eqref{eq:minPn}, Lemma~\ref{lem:sqres}
and \eqref{eq:maxeps}, we obtain that, conditionally on $(X_i)_{i\le n}$, with
probability at least $1-2e^{-\tau}-4\delta$, on $\Omega_0$,
\[
|\hat V|\ \le\
\sqrt{\frac{2\tau}{K}\left(\frac{8\sigma^2\log\big(\cS_{\cA}(n)/\delta\big)}
{\sqrt{\frac nm\kappa_\gamma\Lamz}}+\sigma^2\right)}
+\frac{\tau}{K}\sqrt{2\sigma^2\log(n/\delta)} .
\]
Choosing $\tau=\log(1/\delta)$ gives the announced bound, with
probability at least $1-6\delta$.
\qed

\subsection*{Proof of Proposition~\ref{prop:W}}
For each $k$, write $n_k=nP_n(\cell)$ for the number of observations lying in the cell,
and split these observations into
the in-bag ones, of indices $J^{\mathrm{in}}_k=\{i\in B_k:X_i\in\cell\}$, and the
out-of-bag ones, of indices $J^{\mathrm{out}}_k=\{i\notin B_k:X_i\in\cell\}$, where
$B_k$ is the set of in-bag indices of Section~\ref{sec:framework}. Set
\[
W^{\mathrm{out}}_k=\frac1{n_k}\sum_{i\in J^{\mathrm{out}}_k}\varepsilon_i,
\qquad
W^{\mathrm{in}}_k=\frac1{n_k}\sum_{i\in J^{\mathrm{in}}_k}\varepsilon_i
\]
when $n_k\ge1$, and $W^{\mathrm{out}}_k=W^{\mathrm{in}}_k=0$ otherwise. On $\Omega_0$,
one has $n_k\ge1$ for every $k$ and
$\hat W=K^{-1}\sum_{k}(W^{\mathrm{out}}_k+W^{\mathrm{in}}_k)$.

\emph{Step 1: the size of the cells.} As in the proof of Proposition~\ref{prop:V},
Lemma~\ref{lem:boot_lower} applied with $v=2d$ and $A_k=\cell$, together with
$\Omega_0\subset\mathcal L$, gives, with probability at least $1-\delta$, on
$\Omega_0$, for every $k$,
\begin{equation}\label{eq:Nlower}
n_k\ \ge\ n\Big(1-\sqrt{8/\gamma}\Big)P^{(k*)}_m(\cell)\ \ge\ \eta,
\qquad \eta:=\frac nm\,\kappa_\gamma\,\Lamz .
\end{equation}

\emph{Step 2: the out-of-bag part.} Let
\[
\mathcal G_k:=\sigma\big(X_1,\dots,X_n,\,I^{(k)}_1,\dots,I^{(k)}_m,\,\xi_k,\,
(Y_i\ind_{\{i\in B_k\}})_{i\le n}\big),
\]
which carries the covariates, the construction indices, $\xi_k$ and the in-bag
responses. Since the $k$-th partition is a function of $X_1,\dots,X_n$,
of the $k$-th construction sample and of $\xi_k$, the cell $\cell$, the integer $n_k$ and the sets
$J^{\mathrm{in}}_k$, $J^{\mathrm{out}}_k$ are $\mathcal G_k$-measurable. We claim that the
residuals $\varepsilon_i$, $i\notin B_k$, are, conditionally on $\mathcal G_k$,
independent, with
\[
\EE\big[e^{s\varepsilon_i}\,\big|\,\mathcal G_k\big]
=\EE\big[e^{s\varepsilon_i}\,\big|\,X_i\big]\le e^{s^2\sigma^2/2}
\qquad\text{for all }s\in\RR .
\]
To see this, fix $U\subset\{1,\dots,n\}$. On the event $\{B_k=U\}$, which belongs to
$\mathcal G_k$, the $\sigma$-field $\mathcal G_k$ is generated by $X_1,\dots,X_n$,
$I^{(k)}_1,\dots,I^{(k)}_m$, $\xi_k$ and $(Y_i)_{i\in U}$. Since
$(I^{(k)}_1,\dots,I^{(k)}_m,\xi_k)$ is independent of $\cD_n$ and the pairs $(X_i,Y_i)$
are independent, the responses $Y_i$, $i\notin U$, are, conditionally on this
$\sigma$-field, independent, each with the conditional law of $Y$ given $X=X_i$. Hence,
on $\{B_k=U\}$, the residuals $\varepsilon_i$, $i\notin U$, are conditionally
independent and satisfy the above bound, by \ref{cond:E}; the events $\{B_k=U\}$
partitioning the space, the claim follows. Hence, for every $s\in\RR$, on $\{n_k\ge1\}$,
as $\#J^{\mathrm{out}}_k\le n_k$,
\[
\EE\big[e^{s W^{\mathrm{out}}_k}\,\big|\,\mathcal G_k\big]
\ \le\ \exp\Big(\frac{s^2\sigma^2\,\#J^{\mathrm{out}}_k}{2n_k^2}\Big)
\ \le\ \exp\Big(\frac{s^2\sigma^2}{2n_k}\Big).
\]
Let $H_k=\{n_k\ge\eta\}$, which belongs to $\mathcal G_k$ and is contained in
$\{n_k\ge1\}$ since $\eta>0$, let $H=\bigcap_kH_k$ and
$\bar W^{\mathrm{out}}=K^{-1}\sum_kW^{\mathrm{out}}_k$. By convexity of the exponential,
$e^{s\bar W^{\mathrm{out}}}\ind_H\le K^{-1}\sum_ke^{s W^{\mathrm{out}}_k}\ind_{H_k}$,
so that
\[
\EE\big[e^{s\bar W^{\mathrm{out}}}\ind_H\big]
\ \le\ \frac1K\sum_{k=1}^K\EE\Big[\ind_{H_k}\,
\EE\big[e^{s W^{\mathrm{out}}_k}\,\big|\,\mathcal G_k\big]\Big]
\ \le\ \exp\Big(\frac{s^2\sigma^2}{2\eta}\Big).
\]
For $s>0$, Markov's inequality applied to
$e^{s\bar W^{\mathrm{out}}}\ind_H$ gives
\[
\PP\big(H\cap\{\bar W^{\mathrm{out}}>t\}\big)
\ \le\ e^{-s t}\,\EE\big[e^{s\bar W^{\mathrm{out}}}\ind_H\big]
\ \le\ \exp\Big(-s t+\frac{s^2\sigma^2}{2\eta}\Big),
\]
which equals $e^{-t^2\eta/(2\sigma^2)}$ for $s=t\eta/\sigma^2$; the same argument
applied to $-\bar W^{\mathrm{out}}$, that is, with $s=-t\eta/\sigma^2$, bounds the
lower tail. Hence $\PP(H\cap\{|\bar W^{\mathrm{out}}|>t\})\le2e^{-t^2\eta/(2\sigma^2)}$,
which equals $\delta$ for $t=\sigma\sqrt{2\log(2/\delta)/\eta}$, the first term of the
announced bound. No union bound, over $\cA$ or over the trees, is needed here.

\emph{Step 3: the in-bag part.} Every in-bag observation lying in $\cell$ appears at least
once among the construction draws falling in $\cell$, so that
$\#J^{\mathrm{in}}_k\le mP^{(k*)}_m(\cell)$, and therefore, by \eqref{eq:Nlower},
$\#J^{\mathrm{in}}_k\le(m/n)n_k/(1-\sqrt{8/\gamma})$. Moreover, the set $B_k$ being
independent of $\cD_n$, Lemma~\ref{lem:localnoise} applies with $J=B_k$ and the level
$\delta/K$. Its bound holds simultaneously for all $A\in\cA$, hence for $A=\cell$,
although this cell depends on $\cD_n$ and on $\xi_k$, and
$\sum_{i\in B_k}\varepsilon_i\ind_{\cell}(X_i)=\sum_{i\in J^{\mathrm{in}}_k}\varepsilon_i$.
Together with a union bound over $k$, this gives, with probability at least $1-\delta$,
for every $k$,
\[
\Big|\sum_{i\in J^{\mathrm{in}}_k}\varepsilon_i\Big|
\ \le\ \sqrt{2\sigma^2\,\#J^{\mathrm{in}}_k\,\log\big(2K\cS_{\cA}(n)/\delta\big)}
\ \le\ 2\sigma\sqrt{\#J^{\mathrm{in}}_k\,\Lamz},
\]
since $\log(2K\cS_{\cA}(n)/\delta)\le\log K+\Lamz\le2\Lamz$. On the event of
\eqref{eq:Nlower}, it follows that
\[
|W^{\mathrm{in}}_k|\ \le\ 2\sigma\sqrt{\frac{(m/n)\,\Lamz}{(1-\sqrt{8/\gamma})n_k}}
\ \le\ 2\sigma\sqrt{\frac{(m/n)\,\Lamz}{(1-\sqrt{8/\gamma})\,\eta}}
\ =\ \frac{2\sigma}{\sqrt\gamma-2\sqrt2}\,\frac mn,
\]
using $(1-\sqrt{8/\gamma})\kappa_\gamma=(\sqrt\gamma-2\sqrt2)^2$.

\emph{Conclusion.} Each of the three steps holds with probability at least
$1-\delta$. By a union bound, with probability at least $1-3\delta$, on
$\Omega_0$, the event $H$ holds by \eqref{eq:Nlower}, and
$|\hat W|\le|\bar W^{\mathrm{out}}|+K^{-1}\sum_k|W^{\mathrm{in}}_k|$ is at most the
announced bound.
\qed

\subsection*{Proof of Proposition~\ref{prop:B}}
Write $C_k=\cell\cap S_X$. By construction $\cX^{**}_k(x)$ and $x$ both belong to $C_k$,
the former because $X_1,\dots,X_n$ belong to $S_X$ almost surely; likewise, the $X_i$
entering $\bar B$ through the $k$-th tree belong to $C_k$. Hence, by \ref{cond:L},
\[
\max\big(|\hat B|,|\bar B|\big)\ \le\ \frac LK\sum_{k=1}^K\diam(C_k)
\ \le\ \frac{L\sqrt d}{K}\sum_{k=1}^Kh_+(C_k)
\ =\ \frac{L\sqrt d}{K}\sum_{k=1}^K\rho(C_k)\,\lambda(C_k)^{1/d},
\]
and, by \ref{cond:X},
\begin{equation}\label{eq:regul}
\lambda(C_k)\ \le\ \frac{P(C_k)}{b}\ =\ \frac{P(\cell)}{b}.
\end{equation}
It remains to bound $P(\cell)$. Conditionally on $\cD_n$, the $k$-th construction
bootstrap sample is independent and identically distributed with law $P_n$, so \eqref{eq:vapnik3} applied with $Q=P_n$,
$Q_n=P^{(k*)}_m$ and $\delta/K$ gives, with probability at least
$1-\delta/K$, for all $A\in\cA$,
\[
P_n(A)\ \le\ \frac{4}{m}\log\left(\frac{4K\,\cS_{\cA}(2m)}{\delta}\right)+2P^{(k*)}_m(A)
\ \le\ \frac{8\Lamz}{m}+2P^{(k*)}_m(A),
\]
since $\cS_{\cA}(2m)\le(2n+1)^{2d}$ and $\log K\le\Lamz$; and \eqref{eq:vapnik3} applied
once with $Q=P$, $Q_n=P_n$ and $\delta$ gives, with probability at least
$1-\delta$, for all $A\in\cA$,
\[
P(A)\ \le\ \frac{4}{n}\log\left(\frac{4\,\cS_{\cA}(2n)}{\delta}\right)+2P_n(A)
\ \le\ \frac{4\Lamz}{n}+2P_n(A).
\]
Combining the two, with a union bound over the $K$ trees for the first one, and using
$m\le n$, we get, with probability at least $1-2\delta$, for every $k$ and every
$A\in\cA$,
\[
P(A)\ \le\ \frac{20}{m}\,\Lamz+4P^{(k*)}_m(A).
\]
Applying this to $A=\cell$ and using the stopping rule \ref{cond:S} on $\Omega_0$,
\[
P(\cell)\ \le\ \frac{20+4c_n}{m}\,\Lamz\ \le\ \frac{7c_n}{m}\,\Lamz,
\]
the last inequality because $20<3\gamma<3c_n$. Plugging this into \eqref{eq:regul} and
using \ref{cond:R}, we obtain, with probability at least $1-2\delta$, on
$\Omega_0$,
\[
\max\big(|\hat B|,|\bar B|\big)\ \le\ L\sqrt d\left(\frac{7c_n\Lamz}{mb}\right)^{1/d}
\frac1K\sum_{k=1}^K\rho(C_k)
\ \le\ L\beta\sqrt d\left(\frac{7c_n\Lamz}{mb}\right)^{1/d}.
\]
\qed

\subsection*{Proof of Theorem~\ref{thm:main}}
On $\Omega_0$ every cell $\cell$ contains at least one observation, so that
$P_n(\cell)>0$ for every $k$, $N_k(x)<\infty$ almost surely, $\gdb(x)$ is well
defined and the decompositions \eqref{eq:decomp} and \eqref{eq:decomp2} hold. Let $\Delta^V_n$,
$\Delta^W_n$ and $\Delta^B_n$ denote the bounds of Propositions~\ref{prop:V}, \ref{prop:W} and
\ref{prop:B}. Since $\cS_{\cA}(n)\le(n+1)^{2d}$ gives $\log(\cS_{\cA}(n)/\delta)\le\Lamz$,
one has $\Delta^V_n+\Delta^W_n+\Delta^B_n\le \Delta_n$, so that, by \eqref{eq:decomp},
\[
\Omega_0\cap\big\{|\gdb(x)-g(x)|>\Delta_n\big\}
\ \subset\
\big(\Omega_0\cap\{|\hat V|>\Delta^V_n\}\big)\cup\big(\Omega_0\cap\{|\hat W|>\Delta^W_n\}\big)
\cup\big(\Omega_0\cap\{|\hat B|>\Delta^B_n\}\big).
\]
Integrating the bound of Proposition~\ref{prop:V} with respect to $(X_i)_{i\le n}$, the
three events on the right have probabilities at most $6\delta$, $3\delta$ and $2\delta$,
which gives $11\delta$. Likewise, by \eqref{eq:decomp2} and $\Delta^W_n+\Delta^B_n=\Delta'_n$, the event
$\Omega_0\cap\{|\gmean(x)-g(x)|>\Delta'_n\}$ is contained in
$(\Omega_0\cap\{|\hat W|>\Delta^W_n\})\cup(\Omega_0\cap\{|\bar B|>\Delta^B_n\})$, of probability at
most $3\delta+2\delta=5\delta$. The last statement follows from
$\PP(A)\le\PP(\Omega_0\cap A)+\PP(\Omega_0^c)$.
\qed

\subsection*{Proof of Corollary~\ref{cor:rate}}
Throughout, $n$ is large enough for the stated inequalities to hold. With $r_n$ as in the
statement, write
\[
\mu=c_n^{2/(d+2)}\left(\frac{n}{\log(2/\delta)}\right)^{d/(d+2)},
\]
so that $m=\Lamz\,\mu$, $K=r_n^{-2}\log(1/\delta)$, $\mu\log(2/\delta)/n=r_n^2$ and
$(c_n/\mu)^{1/d}=r_n$. Since $\Lamz\le C_{d,\delta}\log n$ for $n$ large, with $C_{d,\delta}$ depending only
on $d$ and $\delta$,
\[
(\Lamz r_n)^{d+2}\ \le\ C_{d,\delta}^{d+2}\log(2/\delta)\,
\frac{c_n(\log n)^{d+2}}{n}\ \longrightarrow\ 0
\]
by the condition of the corollary, so that $\Lamz r_n\to0$, and also
$\sqrt{\Lamz}\,r_n\to0$ and $r_n\to0$, since $\Lamz\ge1$. In particular
$m/n=\Lamz r_n^2/\log(2/\delta)\to0$, so that $m\le n$ for $n$ large. Moreover
$K=r_n^{-2}\log(1/\delta)\ge1$ for $n$ large and, since $c_n\log(2/\delta)\ge1$ and
$2/(d+2)<1$, $K\le n^{2/(d+2)}\log(1/\delta)\le n\le4(2n+1)^{2d}/\delta$. Finally $\mu\ge\gamma$ for $n$ large, so
that \ref{cond:large} and \ref{cond:S} can indeed be satisfied by a partition.

\emph{Balancing.} By the choice of $m$,
\[
\sigma\sqrt{\frac{2m\log(2/\delta)}{n\,\kappa_\gamma\,\Lamz}}
=\sigma\sqrt{\frac{2}{\kappa_\gamma}}\sqrt{\frac{\mu\log(2/\delta)}{n}}
=\sigma\sqrt{\frac{2}{\kappa_\gamma}}\;r_n
\]
and
\[
L\beta\sqrt d\left(\frac{7c_n\Lamz}{mb}\right)^{1/d}
=L\beta\sqrt d\left(\frac{7}{b}\right)^{1/d}\left(\frac{c_n}{\mu}\right)^{1/d}
=L\beta\sqrt{d}\left(\frac{7}{b}\right)^{1/d}r_n .
\]

\emph{The remaining terms.} The in-bag term of Proposition~\ref{prop:W} equals
\[
\frac{2\sigma}{\sqrt\gamma-2\sqrt2}\,\frac mn
=\frac{2\sigma}{\sqrt\gamma-2\sqrt2}\,\frac{\Lamz r_n}{\log(2/\delta)}\;r_n ,
\]
and the bracket of the first term of Theorem~\ref{thm:main} is $1+u_n$, with
\[
u_n:=\frac{8\Lamz}{\sqrt{\frac nm\kappa_\gamma\Lamz}}
=8\sqrt{\frac{\Lamz\,m}{n\,\kappa_\gamma}}
=\frac{8}{\sqrt{\kappa_\gamma\log(2/\delta)}}\,\Lamz r_n ,
\]
so that both $u_n$ and the ratio of the in-bag term to $r_n$ tend to $0$. Since
$\log(1/\delta)/K=r_n^2$, the first term of Theorem~\ref{thm:main} is
$\sigma\sqrt{2(1+u_n)}\;r_n$. Similarly, the second term equals
$\sqrt{2\sigma^2\log(n/\delta)}\,r_n^2$, and $\sqrt{2\sigma^2\log(n/\delta)}\,r_n\to0$,
since $\log(n/\delta)\le\Lamz$ and $\sqrt{\Lamz}\,r_n\to0$.

\emph{Conclusion.} Theorem~\ref{thm:main} gives
$\PP(\Omega_0\cap\{|\gdb(x)-g(x)|>A_nr_n\})\le11\delta$, with
\begin{align*}
A_n=\ &\sigma\sqrt{2(1+u_n)}
+\sigma\sqrt{2\log(n/\delta)}\,r_n
+\sigma\sqrt{\frac{2}{\kappa_\gamma}}\\
&+\frac{2\sigma}{\sqrt\gamma-2\sqrt2}\,\frac{\Lamz r_n}{\log(2/\delta)}
+L\beta\sqrt d\left(\frac{7}{b}\right)^{1/d},
\end{align*}
and, by the limits above,
\[
A_n\ \xrightarrow[n\to\infty]{}\ A:=
\sigma\sqrt2+\sigma\sqrt{\frac{2}{\kappa_\gamma}}
+L\beta\sqrt d\left(\frac{7}{b}\right)^{1/d} .
\]
Hence $A_n\le\sqrt2\,A=C$ for $n$ large enough, which is the announced bound. More
precisely, $A_n\le\sqrt2\,A$ as soon as $u_n\le1/4$ and
\[
\sqrt{2\log(n/\delta)}\,r_n
+\frac{2\Lamz r_n}{(\sqrt\gamma-2\sqrt2)\log(2/\delta)}
\ \le\ 2-\sqrt{5/2},
\]
two conditions that only involve $n$, $d$, $\gamma$, $\delta$ and $c_n$, which gives the
uniformity statement. Indeed, write $R_n$ for the left-hand side of the last display, so
that the second and fourth terms of $A_n$ add up to $\sigma R_n$. If $u_n\le1/4$, then
$\sqrt{1+u_n}\le\sqrt{5/4}$, and
\begin{align*}
A_n-\sqrt2\,A\ &\le\ \sigma\Big(\sqrt{5/2}-2\Big)+\sigma R_n\\
&\quad+\big(1-\sqrt2\big)\Big(\sigma\sqrt{\frac{2}{\kappa_\gamma}}
+L\beta\sqrt d\Big(\frac7b\Big)^{1/d}\Big),
\end{align*}
whose last term is nonpositive and whose first two terms add up to a nonpositive number
under the last display.

\emph{The mean forest.} The bound $\Delta'_n$ of Theorem~\ref{thm:main} is the sum of the last
three terms of $\Delta_n$, which only depend on $m$. With the same $m$, the computations above
show that Theorem~\ref{thm:main} gives
$\PP(\Omega_0\cap\{|\gmean(x)-g(x)|>A'_nr_n\})\le5\delta$, with
\[
A'_n=\sigma\sqrt{\frac{2}{\kappa_\gamma}}
+\frac{2\sigma}{\sqrt\gamma-2\sqrt2}\,\frac{\Lamz r_n}{\log(2/\delta)}
+L\beta\sqrt d\left(\frac{7}{b}\right)^{1/d}
\ \xrightarrow[n\to\infty]{}\ A':=\sigma\sqrt{\frac{2}{\kappa_\gamma}}
+L\beta\sqrt d\left(\frac{7}{b}\right)^{1/d},
\]
and $A'_n\le\sqrt2\,A'=C'$ as soon as
\[
\frac{2\Lamz r_n}{(\sqrt\gamma-2\sqrt2)\log(2/\delta)}
\ \le\ \big(\sqrt2-1\big)\sqrt{\frac{2}{\kappa_\gamma}} ,
\]
since, writing $R'_n$ for the left-hand side of this display,
\[
A'_n-\sqrt2\,A'
=\sigma R'_n+\big(1-\sqrt2\big)\Big(\sigma\sqrt{\frac{2}{\kappa_\gamma}}
+L\beta\sqrt d\Big(\frac7b\Big)^{1/d}\Big)
\ \le\ \sigma R'_n-\big(\sqrt2-1\big)\,\sigma\sqrt{\frac{2}{\kappa_\gamma}} ;
\]
this condition again only involves $n$, $d$, $\gamma$, $\delta$ and $c_n$. This
argument does not use the choice of $K$, which only has to satisfy the constraint
$K\le4(2n+1)^{2d}/\delta$ of Theorem~\ref{thm:main}.
\qed

\subsection*{Proof of Theorem~\ref{thm:supnorm}}
We work on $\Omega_\infty$, which belongs to $\cF$. For $x\in S_X$ and $k\le K$, write
$n_k(x)=nP_n(\cell)$, let $\eta=(n/m)\kappa_\gamma\Lamz$, as in the proof of
Proposition~\ref{prop:W}, and denote by $\hat V(x)$, $\hat W(x)$, $\hat B(x)$ and
$\bar B(x)$ the terms of \eqref{eq:decomp} and \eqref{eq:decomp2} at the point $x$.

\emph{Step 1: three uniform events.} Let $E$ be the event of Lemma~\ref{lem:boot_lower},
applied to the rectangles, so that $v=2d$ and $\Lambda_v=\Lamz$. This event does not
depend on the sets $A_1,\dots,A_K$, and on $\Omega_\infty$ every leaf meeting $S_X$
carries at least $\gamma\Lamz$ construction points. Applying the lemma with
$A_k=\cell$, for each $x\in S_X$, therefore gives, on $\Omega_\infty\cap E$,
\begin{equation}\label{eq:sup-nk}
n_k(x)\ \ge\ \eta\qquad\text{for every }k\le K\text{ and every }x\in S_X .
\end{equation}
Let $F_1$ be the event of Lemma~\ref{lem:localnoise} applied with $J=\{1,\dots,n\}$ at
the level $\delta$, on which
$|\sum_{i=1}^n\varepsilon_i\ind_A(X_i)|\le\sqrt{2\sigma^2nP_n(A)\log(2\cS_{\cA}(n)/\delta)}$
for every $A\in\cA$. Let finally $F_2$ be the event, constructed in the proof of
Proposition~\ref{prop:B}, on which $P(A)\le20\Lamz/m+4P^{(k*)}_m(A)$ for every $k\le K$
and every $A\in\cA$. These three events have probabilities at least $1-\delta$,
$1-\delta$ and $1-2\delta$.

\emph{Step 2: the mean forest.} On $\Omega_\infty$, \eqref{eq:decomp2} holds at every
$x\in S_X$. Since $\log(2\cS_{\cA}(n)/\delta)\le\log(2(n+1)^{2d}/\delta)\le\Lamz$,
\eqref{eq:sup-nk} gives, on $\Omega_\infty\cap E\cap F_1$, for every $x\in S_X$,
\[
|\hat W(x)|\ \le\ \frac1K\sum_{k=1}^K
\frac{\big|\sum_{i=1}^n\varepsilon_i\ind_{\cell}(X_i)\big|}{n_k(x)}
\ \le\ \frac1K\sum_{k=1}^K\sqrt{\frac{2\sigma^2\Lamz}{n_k(x)}}
\ \le\ \sqrt{\frac{2\sigma^2\Lamz}{\eta}}
\ =\ \sigma\sqrt{\frac{2m}{n\,\kappa_\gamma}} .
\]
On $\Omega_\infty\cap F_2$, the end of the proof of Proposition~\ref{prop:B}, which uses
\ref{cond:R} and \ref{cond:S} only through the leaves containing $x$, applies at every
$x\in S_X$:
\begin{equation}\label{eq:sup-bias}
\max\big(|\hat B(x)|,|\bar B(x)|\big)\ \le\
L\beta\sqrt d\left(\frac{7c_n\Lamz}{mb}\right)^{1/d}
\qquad\text{for every }x\in S_X .
\end{equation}
Hence $\sup_{x\in S_X}|\gmean(x)-g(x)|\le\bar\Delta'_n$ on
$\Omega_\infty\cap E\cap F_1\cap F_2$, which proves the first bound.

\emph{Step 3: the configurations of leaves.} On $\Omega_\infty$, every leaf meeting
$S_X$ carries at least $\gamma\Lamz>8$ of the $m$ construction points of its tree, so that
each tree has fewer than $m/8$ such leaves. For $j\le d$, let $\mathcal B_j$ be the set
of the finite endpoints of the $j$-th side intervals of all these leaves, over all the
trees, so that $\#\mathcal B_j\le Km/4$. The points of $\mathcal B_j$ and the open
intervals that they delimit partition $\RR$ into at most $2\#\mathcal B_j+1\le Km/2+1$
atoms, and whether an interval with endpoints in $\mathcal B_j\cup\{\pm\infty\}$ contains
a real number only depends on the atom of that number. Hence the configuration
$c(x):=(\cV^{(1*)}_m(x),\dots,\cV^{(K*)}_m(x))$ only depends on the atoms of the
coordinates of $x$, and the set $\mathcal C$ of the configurations $c(x)$, $x\in S_X$,
satisfies $\#\mathcal C\le(Km/2+1)^d\le(Km)^d$, since $Km\ge2$. This set is
$\cF$-measurable, and the supremum in the definition of $\Omega_\infty$ is a maximum over
$\mathcal C$.

\emph{Step 4: the randomization term.} Since all the points of a leaf share the same
draw, $\hat V(x)$ and
$\hat\sigma^2_K(x):=K^{-1}\sum_{k=1}^K\Var(\cE^{**}_k(x)\mid\cF)$ only depend on $x$
through $c(x)$. Conditionally on $\cF$, the set $\mathcal C$ is fixed and finite, and its
elements can be enumerated in an $\cF$-measurable way, for instance through the atoms of
Step~3. Fix $c\in\mathcal C$ and $x\in S_X$ with $c(x)=c$. Step~1 of the proof of
Proposition~\ref{prop:V}, at the point $x$ and with $\tau=\tau_\infty$, shows that
\eqref{eq:bern} fails at $x$ with conditional probability at most
$2e^{-\tau_\infty}=2\delta/(Km)^d$ given $\cF$. A union bound over $\mathcal C$ shows
that, with conditional probability at least $1-2\delta$ given $\cF$, on $\Omega_\infty$,
\eqref{eq:bern} holds at every $x\in S_X$ with $\tau=\tau_\infty$. Moreover,
\eqref{eq:varbound} holds at every $x\in S_X$ on $\Omega_\infty$. On $E$, on the event of
Lemma~\ref{lem:sqres} and on that of \eqref{eq:maxeps}, of probabilities at least
$1-\delta$, $1-\delta$ and $1-2\delta$, \eqref{eq:sup-nk} and
$\log(\cS_{\cA}(n)/\delta)\le\Lamz$ then give, as in Step~4 of the proof of
Proposition~\ref{prop:V},
\[
\sup_{x\in S_X}|\hat V(x)|\ \le\ \bar\Delta^V_n .
\]

\emph{Conclusion.} On $\Omega_\infty$, \eqref{eq:decomp} holds at every $x\in S_X$, so
that
$\sup_x|\gdb(x)-g(x)|\le\sup_x|\hat V(x)|+\sup_x|\hat W(x)|+\sup_x|\hat B(x)|$.
By Steps~2 and~4, the right-hand side is at most $\bar\Delta^V_n+\bar\Delta'_n$ outside the
complements of $E$, $F_1$, $F_2$, of the events of Lemma~\ref{lem:sqres} and of
\eqref{eq:maxeps}, and of the event of the union bound, whose probabilities add up to at
most $\delta+\delta+2\delta+\delta+2\delta+2\delta=9\delta$.
\qed

\subsection*{Proof of Corollary~\ref{cor:supnorm}}
Throughout, $n$ is large enough for the stated inequalities to hold. By the choice of
$m$, $m/n=s_n^2$ and $c_n\Lamz/m=s_n^{d+2}/s_n^2=s_n^d$, so that
\[
\sigma\sqrt{\frac{2m}{n\,\kappa_\gamma}}=\sigma\sqrt{\frac{2}{\kappa_\gamma}}\;s_n
\qquad\text{and}\qquad
L\beta\sqrt d\left(\frac{7c_n\Lamz}{mb}\right)^{1/d}
=L\beta\sqrt d\left(\frac7b\right)^{1/d}s_n ,
\]
that is, $\bar\Delta'_n=\bar C's_n$. Since $\Lamz\le C_{d,\delta}\log n$ for $n$ large, with
$C_{d,\delta}$ depending only on $d$ and $\delta$,
\[
\big(\Lamz s_n^2\big)^{\frac{d+2}{2}}=\frac{c_n\Lamz^{\frac{d+4}{2}}}{n}
\ \le\ C_{d,\delta}^{\frac{d+4}{2}}\,\frac{c_n(\log n)^{\frac{d+4}{2}}}{n}
\ \longrightarrow\ 0
\]
by the condition of the corollary, so that $\Lamz s_n^2\to0$ and $s_n\to0$; in particular
$m\le n$. Moreover, since $c_n\Lamz\ge1$,
$K=\Lamz s_n^{-2}\le\Lamz n^{2/(d+2)}\le n\le4(2n+1)^{2d}/\delta$.
Theorem~\ref{thm:supnorm} therefore applies, and its first bound, which does not use the
choice of $K$, gives the statement on $\gmean$.

For $\gdb$, $Km=n\Lamz$, so that, as soon as $\Lamz\le n$,
\[
\tau_\infty=d\log(n\Lamz)+\log(1/\delta)\ \le\ 2d\log n+\log(1/\delta)\ \le\ \Lamz ,
\]
and also $\log(n/\delta)\le\Lamz$. Writing
$u_n=8\Lamz/\sqrt{(n/m)\kappa_\gamma\Lamz}=8\sqrt{\Lamz/\kappa_\gamma}\;s_n$, we get
\[
\bar\Delta^V_n\ \le\ \sqrt{\frac{2\sigma^2\Lamz}{K}\,(1+u_n)}+\frac{\Lamz}{K}\sqrt{2\sigma^2\Lamz}
\ =\ \sigma\sqrt{2(1+u_n)}\;s_n+\sigma\sqrt{2\Lamz}\;s_n^2 .
\]
Both $u_n$ and $\sqrt{\Lamz}\,s_n$ tend to $0$, since $\Lamz s_n^2\to0$. Hence
$\bar\Delta^V_n\le2\sigma s_n$ as soon as $u_n\le1/2$ and $\sqrt{2\Lamz}\,s_n\le2-\sqrt3$, two
conditions that only involve $n$, $d$, $\gamma$, $\delta$ and $(c_n)$, and the second
bound of Theorem~\ref{thm:supnorm} gives the statement on $\gdb$, since
$2\sigma+\bar C'=\bar C$.
\qed

\bibliographystyle{plainnat}
\bibliography{b2}

\end{document}